\documentclass[11pt,a4paper]{article}
\usepackage[margin=2.4cm]{geometry}
\usepackage{amsmath,amssymb,amsthm,bm,mathtools}
\usepackage{booktabs,multirow,array,longtable,tabularx}
\usepackage{graphicx}
\usepackage{algorithm}
\usepackage{algorithmic}
\usepackage{float}
\usepackage[numbers,sort&compress]{natbib}
\usepackage[hidelinks]{hyperref}
\usepackage{enumitem}
\usepackage{caption}
\usepackage{subcaption}
\usepackage[table]{xcolor}
\newcommand{\ResultTableFont}{\fontsize{9}{10.8}\selectfont}
\newcommand{\ResultNoteFont}{\fontsize{9}{10.6}\selectfont}
\newcommand{\ResultColSep}{0.65pt}
\newcommand{\ResultStretch}{1.02}

\usepackage[T1]{fontenc}
\usepackage{lmodern,microtype,placeins}
\usepackage{needspace}

\setlist{nosep,leftmargin=2em}

\newcommand{\R}{\mathbb{R}}
\newcommand{\dd}{\mathrm{d}}
\newcommand{\ii}{\mathrm{i}}
\newcommand{\F}{\mathcal{F}}

\title{A Fourier-Based PINN--FNO Composite Solver\\[2pt]for Fractional Advection--Diffusion:\\[2pt]
Toward Multi-Dimensional Problems\textsuperscript{*}}
\author{Tian Gong\textsuperscript{a,b,}\thanks{E-mail addresses: gong\_tian@mail.nwpu.edu.cn.}
	\qquad
        Pengbo Xu\textsuperscript{c,}\thanks{E-mail addresses: pbxu@math.ecnu.edu.cn.}
        \qquad
        Lijing Zhao\textsuperscript{a,b,}\thanks{Corresponding author, E-mail addresses: zhaolj17@nwpu.edu.cn.}
        \qquad
        Huimin Zhu\textsuperscript{c,}\thanks{E-mail addresses: 1773042577@qq.com.}\\[6pt]
  \begin{minipage}{0.96\textwidth}
  \centering\footnotesize
  \textsuperscript{a}\,Research Center for Computational Science,
  Northwestern Polytechnical University, Xi'an 710129, China\\[2pt]
  \textsuperscript{b}\,Xi'an Key Laboratory of Scientific Computation and Applied Statistics,
  Northwestern Polytechnical University, Xi'an 710129, China\\[2pt]
  \textsuperscript{c}\,School of Mathematical Sciences, Key Laboratory of MEA (Ministry of Education), Shanghai Key Laboratory of PMMP, East China Normal
  University, Shanghai, China
  \end{minipage}}
\date{}

\begin{document}
\maketitle
\begingroup
  \renewcommand{\thefootnote}{\fnsymbol{footnote}}
  \footnotetext[1]{This work was partially supported by the National Natural Science Foundation
    of China under grants 42450192 and the Natural Science Basic Research Program of Shaanxi
    (Program No.~2025JC-YBMS-012).}
\endgroup

\begin{abstract}

High-dimensional fractional advection--diffusion problems are challenging because the fractional Laplacian introduces costly nonlocal interactions in physical space. We propose a Fourier-based PINN--FNO composite solver as a step toward high-dimensional fractional advection--diffusion. For linear problems, the solution is decomposed into homogeneous evolution and a source-response component. In Fourier space, the fractional Laplacian becomes the multiplier $|k|^\alpha$, allowing a physics-informed neural network to enforce the transformed equation and initial data without directly evaluating the nonlocal integral. For the source-response component, Duhamel's principle gives a time convolution, and a Fourier neural operator learns the source-to-response map. The two outputs are superposed to reconstruct the full solution, with characteristic field amplitudes used for scaling and loss normalization. We test the solver on three one-dimensional problems and one two-dimensional Gaussian diffusion problem over ten fractional orders. In one dimension, it is most competitive at intermediate to high orders, depending on the error metric and solution regularity. For the two-dimensional Gaussian benchmark, it achieves the lowest MAE and RMSE among four neural solvers at all ten orders. In a separate two-dimensional test with a rotating drift, the predicted contours agree with a numerical reference for both the moving pulse and the plume from a fixed source. These results support Fourier-space physics constraints and operator learning as a promising route toward higher-dimensional fractional advection--diffusion, although broader high-dimensional validation remains future work.

\end{abstract}


\section{Introduction}

\subsection{Background and motivation}

Diffusion models describe the transport of matter, energy, and information in many natural and engineered systems~\cite{ref1,ref4}. In classical diffusion, particle displacements typically follow Gaussian statistics, and the mean squared displacement grows linearly in time, $\langle x^2\rangle\propto t$. Observations of complex systems also reveal anomalous transport, including non-Gaussian displacement distributions, long-range correlations, and jumps across length scales~\cite{ref1,ref2}. Such phenomena occur in porous media~\cite{ref7}, complex fluids~\cite{ref4}, and biological systems~\cite{ref9}, where classical diffusion models can fail to capture the observed dynamics.

Space-fractional diffusion models provide a way to describe anomalous transport. In porous media, for example, fractional transport models can reproduce the long tails observed in tracer experiments~\cite{ref3,ref7}. Related applications include fractional Fokker--Planck equations~\cite{ref8} and models of anomalous diffusion in biological tissue~\cite{ref9}. The fractional Laplacian accounts for long jumps through spatially nonlocal interactions~\cite{ref2,ref5}.

Consider a generalized Dirichlet problem with prescribed initial data and exterior values on $\R^d\setminus\Omega$. The governing advection--diffusion equation has the form
\begin{equation}
\partial_t u(x,t)
+
\nabla\cdot(b(x,t)u(x,t))
=
-c(-\Delta)^{\alpha/2}u(x,t)
+
f(x,t),
\quad x\in\Omega\subset\mathbb{R}^{d},
\label{eq:model}
\end{equation}
where $0<\alpha\leq 2$ is the fractional order and $(-\Delta)^{\alpha/2}$ denotes the fractional Laplacian. For $0<\alpha<2$, the operator admits a singular integral representation~\cite{ref5,ref6}. On the whole space, it can also be defined by its Fourier multiplier,
\[
\mathcal{F}
\left[(-\Delta)^{\alpha/2}u\right](k)
=
|k|^\alpha \widehat{u}(k),
\]
which underlies the probabilistic derivation of the corresponding whole-space equation. For $0<\alpha<2$, the negative fractional Laplacian generates a symmetric stable L\'evy process with long jumps~\cite{ref2}. This connection explains its use in models of heavy-tailed displacements and nonlocal transport~\cite{ref3}.

\par
Space-fractional equations also present numerical difficulties. The fractional Laplacian couples spatial degrees of freedom across the domain, increasing both computational cost and memory requirements after discretization. Limited solution regularity and complex spectra pose further difficulties, particularly as the spatial dimension increases. These features motivate the development of efficient, stable solvers that can accommodate problems in several dimensions.

\subsection{Related work}

\subsubsection{Classical numerical methods}

The choice of a discretization for fractional diffusion depends on both the geometry of the domain and the regularity of the solution. On regular grids, finite difference schemes for Riesz derivatives provide stable approximations and admit efficient time-stepping procedures~\cite{ref10,ref11,ref15}. Irregular boundaries favor a variational formulation or a discretization on an unstructured mesh~\cite{ref12,ref14}. When the solution is sufficiently smooth, spectral collocation can yield approximations with high degree of accuracy using relatively few basis functions~\cite{ref13}.

Despite this range of numerical methods, extending the computation to higher dimensions remains costly. The number of spatial degrees of freedom grows rapidly with dimension, and nonlocal interactions couple distant points even on a regular grid. These costs motivate representations in which the fractional operator can be evaluated without assembling a dense spatial matrix.

\subsubsection{Deep learning methods}

Neural networks can approximate continuous functions and mappings between function spaces, providing another approach to the numerical solution of partial differential equations (PDEs)~\cite{ref16,ref18,ref20}. Physics-informed neural networks (PINNs) incorporate the governing equation, initial data, and boundary conditions into a loss function evaluated at collocation points~\cite{ref16,ref17,ref22}. Applications include fluid dynamics, inverse problems, and the simulation of complex physical systems. For fractional PDEs, however, conventional PINNs typically require an additional discretization of the fractional derivative~\cite{ref23,ref24}.

Operator learning approximates mappings between function spaces to facilitate the repeated solution of parameterized PDEs. The Fourier neural operator (FNO) uses Fourier transforms to represent global spatial interactions and has demonstrated generalization across instances of parameterized equations~\cite{ref19}. Physics-informed neural operators incorporate physical constraints to improve generalization and consistency with the governing equations~\cite{ref27,ref28}. DeepONet and related approaches have also advanced the approximation of operators between infinite-dimensional function spaces~\cite{ref20,ref21}.

For fractional PDEs, Pang et al.\ introduced fractional physics-informed neural networks (fPINNs), which combine PINNs with numerical discretizations of fractional operators~\cite{ref23}. Subsequent work has examined higher-dimensional problems, stochastic sampling, and training efficiency, including Monte Carlo fPINNs and variants designed for high-dimensional fractional PDEs~\cite{ref24,ref25}. Deep learning methods based on L\'evy process representations offer another approach in high dimensions~\cite{ref26}. However there are still two limitations exists. The extra discretization required to evaluate a nonlocal residual can make fractional PINNs expensive in higher dimensions. Standard data-driven FNOs capture global interactions but do not explicitly impose the governing equation. The Fourier representation of fractional operators suggests a way to combine physical constraints with operator learning.

\subsection{Scope of this work}

The proposed composite PINN--FNO solver exploits the linearity of advection--diffusion equations involving the spatial fractional Laplacian. The solution separates into two components,
\[
u=u_1+u_2,
\]
where $u_1$ is the contribution from the initial data and $u_2$ is the response to the external source.

For the homogeneous component $u_1$, the Fourier transform replaces the fractional Laplacian with a multiplier and avoids direct discretization of the nonlocal operator in physical space. A PINN approximates the evolution in Fourier space by enforcing the transformed equation and initial data. A numerical inverse Fourier transform then recovers the physical-space solution.

For the inhomogeneous component $u_2$, Duhamel's principle expresses the effect of the source as an integral over time. An FNO approximates the source-to-response map. Fixed characteristic amplitudes derived from the initial spectrum, the source, its response and the response rate determine the field scales and the normalization of the training errors. The numerical experiments compare the composite solver with three neural baselines for prescribed initial data and sources.

Adding the two branch predictions yields the full approximation,
\[
u_{\theta}(x,t)
=
u_{1,\theta}(x,t)
+
u_{2,\theta}(x,t),
\]
where $u_\theta(x,t)$ is a neural network as a continuous approximation to the unknown solution $u(x,t)$. This construction combines physical constraints in Fourier space with neural operator learning and provides a framework for multidimensional fractional advection--diffusion problems.

\Needspace{10\baselineskip}
\section{Fourier-based composite neural network}

\subsection{Problem decomposition and overview}
For a constant drift $b(x,t)=\mu$, the operator in \eqref{eq:model} reduces to
\begin{equation}
\mathcal{A}:=\partial_t+c(-\Delta)^{\alpha/2}+\mu\cdot\nabla.
\label{eq:model_c}
\end{equation}
To apply the Fourier representation, we first consider homogeneous exterior data, $u(x,t)=0$ for $x\in\mathbb R^d\setminus\Omega$, as used in the numerical experiments. We extend $u_0$ and $f$ by zero outside $\Omega$ and regard \eqref{eq:model} as a whole-space problem. The case $\Omega=\mathbb R^d$ is included by replacing the exterior condition with decay at infinity. Under this formulation, the linearity of $\mathcal A$ gives the decomposition
\begin{equation}
u(x,t)=u_1(x,t)+u_2(x,t),
\end{equation}
where $u_1$ solves the homogeneous initial-value problem
\begin{equation}
\begin{cases}
\mathcal{A}u_1(x,t)=0,&x\in\R^d,\ t\in(0,T],\\
u_1(x,0)=u_0(x),&x\in\R^d;
\end{cases}
\label{eq:u1}
\end{equation}
and $u_2$ solves the forced problem with zero initial data,
\begin{equation}
\begin{cases}
\mathcal{A}u_2(x,t)=f(x,t),&x\in\R^d,\ t\in(0,T],\\
u_2(x,0)=0,&x\in\R^d.
\end{cases}
\label{eq:u2}
\end{equation}
Both components satisfy the same homogeneous exterior condition, and their sum recovers the solution of \eqref{eq:model}. Nonzero exterior data would require an additional lifting term and are not considered here.
\par
\begin{figure}[htbp]
    \centering
\includegraphics[width=0.82\linewidth]{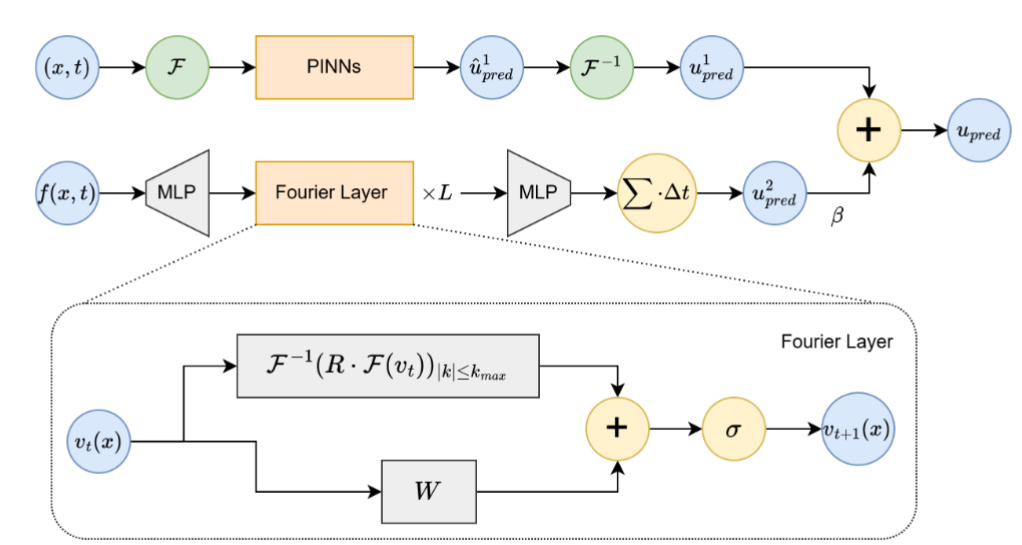}
\caption{Overview of the Fourier-based composite neural network. The upper branch evolves the initial data, and the lower branch approximates the source response.}
    \label{fig:png1}
\end{figure}

The two components have different structures. For $u_1$, a spatial Fourier transform reduces the nonlocal evolution to an ordinary differential equation in time for each wavevector. For $u_2$, Duhamel's principle expresses the accumulated contribution of the source as a convolution integral, whose associated operator can be approximated by an FNO. Figure~\ref{fig:png1} illustrates the procedure. The frequency-domain PINN predicts $\widehat{u}_{1,\rm pred}(k,t)$, and numerical Fourier inversion yields $u_{1,\rm pred}(x,t)$. The FNO supplies $u_{2,\rm pred}(x,t)$. Their sum gives the final prediction
\begin{equation}
u_{\rm pred}(x,t)=u_{1,\rm pred}(x,t)+u_{2,\rm pred}(x,t).
\label{eq:strict_sum}
\end{equation}

\subsection{Frequency-domain PINN for the homogeneous component}
The PINN formulation~\cite{ref16,ref17} is applied to the real and imaginary parts of the transformed evolution equation. This section derives their coupled system and the loss used to enforce it.

\subsubsection{Fourier formulation and separation}
The spatial Fourier transform in \eqref{eq:u1} is defined using the symmetric normalization
\begin{equation}\label{eq:fourier_definition}
\widehat{u}(k,t)\mathrel{\coloneqq}\F[u](k,t)=\frac{1}{(2\pi)^{d/2}}\int_{\R^d}u(x,t)e^{-\ii x\cdot k}\,\dd x.
\end{equation}
Combining \eqref{eq:model_c} with $\F[(-\Delta)^{\alpha/2}u]=|k|^\alpha\widehat{u}$ and $\F[\nabla u]=\ii k\widehat{u}$ gives
\begin{equation}
\begin{cases}
\partial_t\widehat{u}_1(k,t)+c|k|^{\alpha}\widehat{u}_1(k,t)+\ii\mu\cdot k\,\widehat{u}_1(k,t)=0,&k\in\R^d,\ t\in(0,T],\\
\widehat{u}_1(k,0)=\widehat{u}_0(k),&k\in\R^d.
\end{cases}
\label{eq:freq_pde}
\end{equation}
Although $u_1$ is real-valued in physical space, its Fourier transform is generally complex. Its real and imaginary parts are denoted by $v$ and $w$, respectively, so that
\begin{equation}
\widehat{u}_1(k,t)=v(k,t)+\ii w(k,t).
\end{equation}
Separating the real and imaginary parts of \eqref{eq:freq_pde} gives the equivalent coupled real system
\begin{equation}
\begin{cases}
\partial_t v+c|k|^{\alpha}v-(\mu\cdot k)w=0,\\
w(k,0)=\mathrm{Im}\,\widehat{u}_0(k),\\
\partial_t w+c|k|^{\alpha}w+(\mu\cdot k)v=0,\\
v(k,0)=\mathrm{Re}\,\widehat{u}_0(k).
\end{cases}
\label{eq:real_imag_system}
\end{equation}
The Fourier transform thus reduces the nonlocal evolution to the coupled real system \eqref{eq:real_imag_system}. The following formulation specifies the network and the loss used to approximate this system.

\subsubsection{Network architecture and loss function}

Consider the initial-boundary value problem
\begin{equation}
\begin{cases}
    \mathcal{A}u(x,t)=f(x,t),
    & x\in \Omega,\quad t\in(0,T],\\
    u(x,0)=u_0(x),
    & x\in\Omega,\\
    \mathcal{B}u(x,t)=g(x,t),
    & x\in\partial\Omega,\quad t\in(0,T],
\end{cases}
\label{eq:general_pinn_problem}
\end{equation}
where \(\Omega\subset\mathbb{R}^d\) is the spatial domain, \(\mathcal{A}\) is the differential operator in the governing equation, \(\mathcal{B}\) is the boundary operator, and \(u_0\) and \(g\) specify the initial and boundary data, respectively.

A PINN uses a neural network \(u_\theta(x,t)\) as a continuous approximation to the unknown solution \(u(x,t)\). Automatic differentiation supplies the derivatives needed to evaluate the equation residual. The training loss combines this residual with discrepancies in the initial and boundary data. The network defines a map
\begin{equation}
    \mathcal{N}_{\theta}:(x,t)\in\mathbb{R}^{d+1}
    \mapsto u_{\theta}(x,t)\in\mathbb{R},
\end{equation}
where \(\theta\) denotes its trainable parameters. A standard choice is a fully connected feedforward network with \(L\) layers,
\begin{equation}
    z^{(0)}=(x,t),
    \qquad
    z^{(\ell)}
    =
    \sigma\left(W^{(\ell)}z^{(\ell-1)}+b^{(\ell)}\right),
    \quad
    \ell=1,\ldots,L-1,
\end{equation}
with a linear output layer
\begin{equation}
    u_\theta(x,t)
    =
    W^{(L)}z^{(L-1)}+b^{(L)},
\end{equation}
here \(W^{(\ell)}\) and \(b^{(\ell)}\) are the weight matrix and bias vector at layer \(\ell\), and \(\sigma\) is a nonlinear activation function. Since the PDE residual involves derivatives of the output, PINNs often use a smooth activation such as \(\tanh\) to obtain well-behaved derivatives through automatic differentiation.

Let the interior, initial, and boundary collocation sets be
\[
    \mathcal{P}_{r}
    =
    \{(x_i^r,t_i^r)\}_{i=1}^{N_r}
    \subset \Omega\times(0,T],
\]
\[
    \mathcal{P}_{ic}
    =
    \{x_j^{ic}\}_{j=1}^{N_{ic}}
    \subset\Omega,
    \qquad
    \mathcal{P}_{bc}
    =
    \{(x_m^{bc},t_m^{bc})\}_{m=1}^{N_{bc}}
    \subset\partial\Omega\times(0,T].
\]
The network approximation \(u_\theta\) gives the equation residual
\begin{equation}
    r_\theta(x,t)
    =
    \mathcal{A}u_\theta(x,t)-f(x,t).
\end{equation}
The corresponding residual, initial-condition, and boundary-condition losses are
\begin{equation}
    \mathcal{L}_{r}(\theta)
    =
    \frac{1}{N_r}
    \sum_{i=1}^{N_r}
    \left|
        r_\theta(x_i^r,t_i^r)
    \right|^2,
\end{equation}
\begin{equation}
    \mathcal{L}_{ic}(\theta)
    =
    \frac{1}{N_{ic}}
    \sum_{j=1}^{N_{ic}}
    \left|
        u_\theta(x_j^{ic},0)-u_0(x_j^{ic})
    \right|^2,
\end{equation}
\begin{equation}
    \mathcal{L}_{bc}(\theta)
    =
    \frac{1}{N_{bc}}
    \sum_{m=1}^{N_{bc}}
    \left|
        \mathcal{B}u_\theta(x_m^{bc},t_m^{bc})-g(x_m^{bc},t_m^{bc})
    \right|^2.
\end{equation}
The overall training objective is
\begin{equation}
    \mathcal{L}_{PINN}(\theta)
    =
    \omega_r\mathcal{L}_{r}(\theta)
    +
    \omega_{ic}\mathcal{L}_{ic}(\theta)
    +
    \omega_{bc}\mathcal{L}_{bc}(\theta),
\label{eq:general_pinn_loss}
\end{equation}
where the weights \(\omega_r\), \(\omega_{ic}\), and \(\omega_{bc}\) may be fixed or adjusted during training to account for differences in the magnitudes of the loss terms. Minimizing \eqref{eq:general_pinn_loss} fits the initial and boundary data while penalizing violations of the governing equation at interior collocation points.

\begin{figure}[!htbp]
    \centering
    \includegraphics[width=0.98\linewidth]{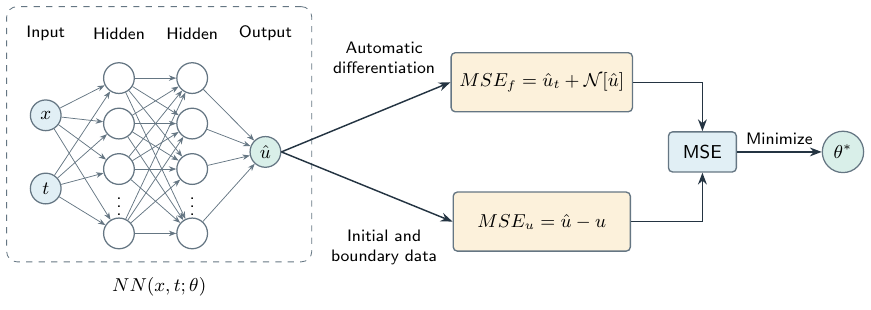}
    \caption{The PINN architecture underlying the frequency-domain branch. The schematic shows the general initial-boundary value formulation in physical coordinates.}
    \label{fig:png2}
\end{figure}

Figure~\ref{fig:png2} illustrates the general PINN construction for an initial-boundary value problem. We use this construction as the starting point for the frequency-domain network.
\FloatBarrier

\subsubsection{The architecture of the frequency-domain PINN}
Now we apply the above mentioned network architecture to the transformed coupled system~\eqref{eq:real_imag_system}.

The frequency-domain PINN uses two constraints, one on the residual of the transformed equation and the other on the Fourier transform of the initial data. We first describe the real part of the loss.

Denote the network approximations to the real and imaginary components by
\[
    v_{\theta_1}(k,t)\approx \mathrm{Re}\,\widehat{u}_1(k,t),\qquad w_{\theta_1}(k,t)\approx \mathrm{Im}\,\widehat{u}_1(k,t).
\]
Let $\Omega_k$ denote the truncated frequency domain used for collocation. For real-valued data in one dimension, conjugate symmetry permits sampling on $[0,K_{\max}]$. In two dimensions the sampled region is $[-K_{\max},K_{\max}]^2$. Since the real part of the transformed evolution equation satisfies
\begin{equation}
    \partial_t v(k,t)
    +
    c|k|^\alpha v(k,t)
    -
    (\mu\cdot k)w(k,t)
    =
    0,
    \qquad k\in\Omega_k,\quad t\in(0,T],
    \label{eq:real_part_equation}
\end{equation}
then substituting the network predictions into this equation gives the residual
\begin{equation}
    r_v(k,t;\theta_1)
    =
    \partial_t v_{\theta_1}(k,t)
    +
    c|k|^\alpha v_{\theta_1}(k,t)
    -
    (\mu\cdot k)w_{\theta_1}(k,t),
    \label{eq:real_part_residual}
\end{equation}
where we compute \(\partial_t v_{\theta_1}\) by automatic differentiation. Note that here the fractional Laplacian enters through the multiplier \(|k|^\alpha\), so evaluating the residual requires neither a fractional difference scheme nor singular integral quadrature in physical space.

Let the residual collocation set be
\[
\mathcal{P}_{r}
=
\{(k_i,t_i)\}_{i=1}^{N_r}
\subset
\Omega_k\times(0,T],
\]
and define the scale of the Fourier-domain solution by
\begin{equation}
S_{\hat u}
=
\max\!\left\{\left|\widehat{u}_0(0)\right|,\varepsilon\right\}.
\end{equation}
Here, $\varepsilon>0$ is used to prevent division by a vanishingly small denominator. For this initial profile, a uniform characteristic amplitude is applied across all frequencies and time steps. By scaling the two network outputs by this factor, we obtain the predicted real and imaginary parts in Fourier space. The residual loss for the real component is given by
\begin{equation}
\mathcal{L}_{eq}^{v}(\theta_1)
=
\frac{1}{N_r}
\sum_{i=1}^{N_r}
\left|
\frac{
r_v(k_i,t_i;\theta_1)
}
{S_{\hat u}}
\right|^2 .
\label{eq:real_eq_loss}
\end{equation}

On the initial collocation set
\[
\mathcal{P}_{ic}
=
\{k_j^0\}_{j=1}^{N_{ic}}
\subset\Omega_k ,
\]
the same scale defines the initial-condition loss for the real component,
\begin{equation}
\mathcal{L}_{ic}^{v}(\theta_1)
=
\frac{1}{N_{ic}}
\sum_{j=1}^{N_{ic}}
\left|
\frac{
v_{\theta_1}(k_j^0,0)
-
\mathrm{Re}\,\widehat{u}_0(k_j^0)
}
{S_{\hat u}}
\right|^2 .
\label{eq:real_ic_loss}
\end{equation}
With weights $\omega_{eq}^{v}$ and $\omega_{ic}^{v}$ for the residual and initial-condition losses, respectively, the objective for the real part alone is
\begin{equation}
    \mathcal{L}_{PINN}^{v}(\theta_1)
    =
    \omega_{eq}^{v}\mathcal{L}_{eq}^{v}(\theta_1)
    +
    \omega_{ic}^{v}\mathcal{L}_{ic}^{v}(\theta_1),
    \label{eq:real_pinn_loss}
\end{equation}
In this objective, \(\mathcal{L}_{eq}^{v}\) penalizes violations of the real part of the Fourier-domain equation, while \(\mathcal{L}_{ic}^{v}\) penalizes discrepancies from the transformed initial data at \(t=0\). Their relative contributions are controlled by \(\omega_{eq}^{v}\) and \(\omega_{ic}^{v}\).

In contrast to the original PINN, we introduce relative error---replacing the traditional absolute error---for both loss terms. This approach tackles the challenge posed by the small numerical magnitude of the solution or initial values in the frequency domain, thereby preventing the absolute error from being masked. This is one of the key contributions of our work.
\par
The imaginary component is treated analogously, with residual loss \(\mathcal{L}_{eq}^{w}\) and initial-condition loss \(\mathcal{L}_{ic}^{w}\).

The total loss for the frequency-domain PINN is
\begin{equation}
\begin{aligned}
    \mathcal{L}_{PINN}(\theta_1)
    =
    &
    \omega_{eq}^{v}\mathcal{L}_{eq}^{v}(\theta_1)
    +
    \omega_{ic}^{v}\mathcal{L}_{ic}^{v}(\theta_1)
    +
    \omega_{eq}^{w}\mathcal{L}_{eq}^{w}(\theta_1)
    +
    \omega_{ic}^{w}\mathcal{L}_{ic}^{w}(\theta_1).
\end{aligned}
\label{eq:frequency_pinn_total_loss}
\end{equation}

Minimizing this loss constrains the network output
\[
    \widehat{u}_{1,\theta_1}(k,t)
    =
    v_{\theta_1}(k,t)
    +
    i w_{\theta_1}(k,t)
\]
to satisfy the governing equation and initial data in Fourier space. After training, a numerical inverse Fourier transform recovers the homogeneous solution in physical space,
\[
    u_{1,\theta_1}(x,t)
    =
    \mathcal{F}^{-1}
    \left[
        \widehat{u}_{1,\theta_1}(k,t)
    \right](x,t).
\]

\subsection{Fourier neural operator for the inhomogeneous component}
Duhamel's principle expresses the response as a time integral of spatial convolutions, motivating the spectral layers of the Fourier neural operator~\cite{ref19}.

\subsubsection{The source-to-response operator}

For the inhomogeneous component \(u_2\), consider the whole-space problem with zero initial data
\begin{equation}
\begin{cases}
    \mathcal{A}u_2(x,t)=f(x,t),
    & x\in\mathbb{R}^d,\quad t\in(0,T],\\
    u_2(x,0)=0,
    & x\in\mathbb{R}^d,
\end{cases}
\label{eq:u2_recalled}
\end{equation}
where \(\mathcal{A}\) is the linear operator governing fractional diffusion and \(f(x,t)\) is the external source. With zero initial data, \(u_2\) is determined entirely by \(f\). The inhomogeneous problem thus defines a source-to-response operator,
\begin{equation}
    \mathcal{G}: f \mapsto u_2.
\end{equation}
An FNO approximates this operator through
\begin{equation}
    u_{2,\theta_2}
    =
    \mathcal{G}_{\theta_2}(f)
    \approx
    u_2,
\end{equation}
where \(\theta_2\) denotes the trainable parameters of the FNO branch.

Motivated by Duhamel's principle, let $K(x,t)$ denote the Green kernel of the linear evolution semigroup. The solution with zero initial data can be written as
\begin{equation}
    u_2(x,t)
    =
    \int_0^t
    \int_{\mathbb{R}^d}
    K(x-y,t-s)f(y,s)
    \,\mathrm{d}y\,\mathrm{d}s.
\label{eq:duhamel}
\end{equation}
At time \(t\), the solution \(u_2(x,t)\) accumulates the contributions of the source \(f(\cdot,s)\) over \(s\in[0,t]\), each propagated by \(K(\cdot,t-s)\). Specifically, the inner integral constitutes a spatial convolution,
\[
    \int_{\mathbb{R}^d}
    K(x-y,t-s)f(y,s)\,\mathrm{d}y
    =
    [K(\cdot,t-s)*f(\cdot,s)](x).
\]
On a uniform time grid, let
\[
    t_i=i\Delta t,\qquad \Delta t=\frac{T}{M}.
\]
A quadrature approximation gives
\begin{equation}
    u_2(x,t_i)
    \approx
    \sum_{j=0}^{i-1}
    \Delta t\,
    [K(\cdot,t_i-t_j)*f(\cdot,t_j)](x).
\label{eq:duhamel_discrete}
\end{equation}
These convolutions are efficiently computed in Fourier space via:
\begin{equation}
    K*f
    =
    (2\pi)^{d/2}\,\mathcal{F}^{-1}
    \left(
        \mathcal{F}[K]\cdot \mathcal{F}[f]
    \right).
\label{eq:conv_theorem}
\end{equation}

Duhamel's formula reveals two key characteristics of the mapping $f\mapsto u_2$: the response accumulates over time, and the contribution from each past time step takes the form of a spatial convolution. Since an FNO spectral layer parameterizes convolution operators via Fourier transforms---applying a learned multiplier in the frequency domain and transforming back---its architecture inherently preserves this Fourier multiplier structure. This makes the FNO a natural candidate for approximating the solution operator $\mathcal G:f\mapsto u_2$.

Consequently, the network bypasses the need to construct the exact Green's kernel $K$. Instead, the training data directly determine an approximate response operator $\mathcal G_{\theta_2}$ that yields the inhomogeneous component $u_2$ for a given source $f$. This approach avoids the explicit evaluation of the high-dimensional kernel in Duhamel's integral while fully retaining the computational advantages of Fourier-space convolution.

Given this strong theoretical alignment, we next provide a brief overview of the FNO framework. In the following section, we outline its core architectural components---specifically, the Fourier layer and the iterative spectral updates---which form the foundation for our proposed model.

\subsubsection{FNO architecture}

The FNO framework comprises three main components: a lifting layer, a series of spectral convolution layers, and an output projection. The input tensor $a$ is first lifted to a higher-dimensional feature space via a pointwise map $P$:
\begin{equation}
    v_0(x,t)=P(a(x,t)),
\end{equation}
where $a$ represents the source values and spatial-temporal coordinates, and $v_0$ denotes the initial latent representation.

Subsequently, the network processes this representation through a sequence of spectral convolution layers. Each layer $\ell$ is defined as:
\begin{equation}
    v_{\ell+1}
    =
    \sigma
    \left(
        W_{\ell}v_{\ell}
        +
        \mathcal{F}^{-1}
        \left(
            R_{\ell}\cdot \mathcal{F}(v_{\ell})
        \right)
    \right),
    \qquad
    \ell=0,1,\ldots,L_f-1,
\label{eq:fno_layer}
\end{equation}
Here, $W_\ell$ performs local channel mixing, while the learnable complex weights $R_\ell$ represent a global convolution kernel in Fourier space. The operators $\mathcal F$ and $\mathcal F^{-1}$ denote the discrete Fourier transform and its inverse, respectively. The nonlinearity $\sigma$ can be, for instance, the Gaussian Error Linear Unit (GELU).

The spectral convolution typically retains a finite set of low-frequency modes. Let
\[
    \widehat{v}_{\ell}=\mathcal{F}(v_{\ell}).
\]
Then the update rule in the Fourier domain is given by:
\begin{equation}
    \widehat{y}_{\ell}(k)
    =
    R_{\ell}(k)\widehat{v}_{\ell}(k),
    \qquad |k|\le m,
\label{eq:fno_low_mode}
\end{equation}
Here, modes with $|k|>m$ are truncated (set to zero). This truncation captures the dominant global response using a finite number of parameters while reducing the computational cost of the spectral update. After $L_f$ layers, a pointwise projection $Q$ maps the final latent representation back to the inhomogeneous component:
\begin{equation}
    u_{2,\theta_2}(x,t)
    =
    Q(v_{L_f}(x,t)).
\label{eq:fno_projection}
\end{equation}

Finally, we note that the term $W_\ell v_\ell$ acts locally on the channels, whereas $\mathcal F^{-1}(R_\ell\cdot\mathcal F(v_\ell))$ couples spatial locations through convolution. Together, these two operations enable the FNO to effectively approximate the source-to-response operator.

While the PINN evaluates constraints on the point sets $\mathcal P_r$ and $\mathcal P_{ic}$, the FNO operates on discretized functions, taking the source represented on a space-time grid as input. The training set is defined as:
\begin{equation}
    \mathcal{D}_{FNO}
    =
    \left\{
        \left(a^{(n)},u_2^{(n)}\right)
    \right\}_{n=1}^{N_{\mathrm{train}}},
\end{equation}
with $a^{(n)}$ being the input tensor and $u_2^{(n)}$ the reference response.

For one spatial dimension, given the spatial and temporal grids $\{x_s\}_{s=1}^{N_s}$ and $\{t_i\}_{i=0}^{M}$, the input tensor takes the form:
\begin{equation}
    a(x_s,t_i)
    =
    \bigl(f(x_s,t_i),x_s,t_i\bigr),
    \qquad
    a\in \mathbb{R}^{(M+1)\times N_s\times 3}.
\label{eq:fno_input_1d}
\end{equation}
In two spatial dimensions, on the grid $\{(x_p,y_q)\}_{p=1,q=1}^{N_x,N_y}$, the input becomes:
\begin{equation}
    a(x_p,y_q,t_i)
    =
    \bigl(f(x_p,y_q,t_i),x_p,y_q,t_i\bigr),
    \qquad
    a\in \mathbb{R}^{(M+1)\times N_x\times N_y\times 4}.
\label{eq:fno_input_2d}
\end{equation}
If responses across fractional orders are required, $\alpha$ can be incorporated as an additional constant input channel.

The FNO predicts the inhomogeneous solution on this grid:
\begin{equation}
    u_{2,\theta_2}^{(n)}
    =
    \mathcal{G}_{\theta_2}\left(a^{(n)}\right).
\end{equation}
yielding outputs in $\mathbb R^{(M+1)\times N_s}$ for 1D and $\mathbb R^{(M+1)\times N_x\times N_y}$ for 2D.

To account for varying response magnitudes, let $\mathcal D_h$ be the space-time grid of target responses. For the $n$-th sample, we define a scale factor:
\begin{equation}
S_{u_2}^{(n)}
=
\max\!\left\{
\frac{1}{|\mathcal{D}_h|}
\sum_{(x,t)\in\mathcal{D}_h}
\left|u_2^{(n)}(x,t)\right|,\varepsilon
\right\},
\end{equation}
Here, $\varepsilon>0$ prevents division by a small denominator. The scale-normalized loss for the predicted response is then formulated as:
\begin{equation}
\mathcal{L}_{u_2}(\theta_2)
=
\frac{1}{N_{\mathrm{train}}}
\sum_{n=1}^{N_{\mathrm{train}}}
\frac{1}{|\mathcal{D}_h|}
\sum_{(x,t)\in\mathcal{D}_h}
\left|
\frac{
\mathcal{G}_{\theta_2}(a^{(n)})(x,t)
-
u_2^{(n)}(x,t)
}
{
S_{u_2}^{(n)}
}
\right|^2 .
\label{eq:fno_loss_relative}
\end{equation}

For the 1D case, the network is designed to predict the rate of change of the response over each time interval. It first divides the source input by its training amplitude, predicts the normalized rate, multiplies the rate by the same amplitude, and finally integrates over time. The numerical experiments detail the specific rate and endpoint terms associated with Eq.~\eqref{eq:fno_loss_relative}.

\Needspace{10\baselineskip}
\subsection{Coupling the PINN and FNO branches}
The frequency-domain PINN approximates the homogeneous component as
\[
    \widehat{u}_{1,\theta_1}(k,t)
    =
    v_{\theta_1}(k,t)
    +
    i w_{\theta_1}(k,t),
\]
and a numerical inverse Fourier transform gives its physical-space prediction
\begin{equation}
    u_{1,\theta_1}(x,t)
    =
    \mathcal{F}^{-1}
    \left[
        \widehat{u}_{1,\theta_1}(k,t)
    \right](x,t).
\label{eq:u1_pred}
\end{equation}
The FNO approximates the inhomogeneous component as
\begin{equation}
    u_{2,\theta_2}(x,t)
    =
    \mathcal{G}_{\theta_2}(a)(x,t),
\label{eq:u2_pred}
\end{equation}
where \(a\) contains the source \(f\) and the spatial-temporal coordinates. The full prediction follows by linear superposition,
\begin{equation}
    u_{\theta}(x,t)
    =
    u_{1,\theta_1}(x,t)
    +
    u_{2,\theta_2}(x,t).
\label{eq:final_superposition}
\end{equation}
This coupling scheme inherently reflects the decomposition of the original equation. Each branch serves a distinct physical role, and the overall approximation error can be attributed to three sources: the homogeneous branch, the source-response branch, and the numerical inverse Fourier transform. The detailed procedure is summarized in Algorithm~\ref{alg:pinn_fno_general}.

\begin{algorithm}[htbp]
\small
\caption{Composite solver with a frequency-domain PINN and an FNO}
\label{alg:pinn_fno_general}
\begin{algorithmic}[1]
\STATE \textbf{Inputs} Initial condition \(u_0\) and source \(f\).
\STATE \textbf{Training data} Fourier-domain residual points \(\mathcal{P}_{r}\), initial points \(\mathcal{P}_{ic}\), and FNO training set
$\mathcal{D}_{FNO}
    =
    \{(a^{(n)},u_2^{(n)})\}_{n=1}^{N_{\mathrm{train}}}$.

\STATE \textbf{Output} Approximation \(u_{\theta}(x,t)\) to the full solution.

\vspace{0.4em}
\STATE \textbf{Step 1. Approximate the homogeneous component with the PINN.}
\STATE Divide the Fourier residual and initial errors by \(S_{\hat u}\) as in \eqref{eq:real_eq_loss} and \eqref{eq:real_ic_loss}, and form
\begingroup\setlength{\belowdisplayskip}{1pt}\setlength{\belowdisplayshortskip}{1pt}
\begin{align*}
    \mathcal{L}_{PINN}(\theta_1)
    =
    \omega_{eq}^{v}\mathcal{L}_{eq}^{v}(\theta_1)
    +
    \omega_{ic}^{v}\mathcal{L}_{ic}^{v}(\theta_1)
    +
    \omega_{eq}^{w}\mathcal{L}_{eq}^{w}(\theta_1)
    +
    \omega_{ic}^{w}\mathcal{L}_{ic}^{w}(\theta_1).
\end{align*}\endgroup
\STATE Optimize the PINN parameters,
$
    \theta_1^\ast
    =
    \arg\min_{\theta_1}
    \mathcal{L}_{PINN}(\theta_1).
$
\STATE Apply the numerical inverse Fourier transform to obtain
$
    u_{1,\theta_1^\ast}(x,t)
    =
    \mathcal{F}^{-1}
    \left[
        \widehat{u}_{1,\theta_1^\ast}
    \right](x,t).
$

\vspace{0.4em}
\STATE \textbf{Step 2. Learn the inhomogeneous solution operator with the FNO.}
\STATE Assemble the source and coordinates into the input tensor \(a=a(f,x,t)\).
\STATE Define the FNO mapping
$
    \mathcal{G}_{\theta_2}:a\mapsto u_{2,\theta_2}.
$
\STATE On \(\mathcal{D}_{FNO}\), form the scale-normalized response loss
\[
\mathcal{L}_{FNO}(\theta_2)
    =
    \frac{1}{N_{\mathrm{train}}}
    \sum_{n=1}^{N_{\mathrm{train}}}
    \frac{1}{|\mathcal{D}_h|}
    \sum_{(x,t)\in\mathcal{D}_h}
    \left|
        \frac{\mathcal{G}_{\theta_2}(a^{(n)})(x,t)-u_2^{(n)}(x,t)}{S_{u_2}^{(n)}}
    \right|^2.
\]
\STATE Use the training loss for the relevant dimension as specified in Section~\ref{sec:settings}. Optimize the FNO parameters,
$
    \theta_2^\ast
    =
    \arg\min_{\theta_2}
    \mathcal{L}_{FNO}(\theta_2).
$
\STATE With the PINN and hidden layers fixed, refit the final affine map of the FNO once on the training data. Compute the inhomogeneous component,
$
    u_{2,\theta_2^\ast}(x,t)
    =
    \mathcal{G}_{\theta_2^\ast}(a)(x,t).
$

\vspace{0.4em}

\STATE \textbf{Return} $u_{\theta}(x,t)
    =
    u_{1,\theta_1^\ast}(x,t)
    +
    u_{2,\theta_2^\ast}(x,t).$
\end{algorithmic}
\end{algorithm}

\FloatBarrier

\Needspace{18\baselineskip}
\section{Numerical experiments}

We evaluate the proposed method on four benchmark problems involving the fractional Laplacian. The first three are one-dimensional cases featuring, respectively: a smooth exact solution, an advection term, and initial data with limited regularity. The fourth is a two-dimensional fractional diffusion problem. We also compare solution contours for a fifth problem with a spatially and temporally varying drift in Section~\ref{sec:rotating}.

For the first four problems, the analytical solution serves as the reference. We measure the accuracy of the full solution using the Mean Absolute Error (MAE) and Root Mean Squared Error (RMSE), defined as:

\begin{equation}
\mathrm{MAE}
=
\frac{1}{N}
\sum_{i=1}^{N}
|u_i-\tilde u_i|,
\end{equation}

\begin{equation}
\mathrm{RMSE}
=
\sqrt{
\frac{1}{N}
\sum_{i=1}^{N}
(u_i-\tilde u_i)^2
},
\end{equation}
where $u_i$ and $\tilde{u}_i$ denote the exact and predicted values at the $i$-th point, respectively, and $N$ is the total number of evaluation points.

All test problems are formulated on $\mathbb R^d$. For bounded $\Omega\subset\mathbb R^d$, the initial data and source are extended by zero outside $\Omega$, so the homogeneous exterior Dirichlet condition is enforced by construction. For $\Omega=\mathbb R^d$, the data decay at infinity. The Fourier multiplier therefore provides a unified representation, while the bounded interval in the one-dimensional examples serves as the support and evaluation region.
\subsection{Experimental settings}\label{sec:settings}

Unless otherwise specified, the experiments use the common settings listed in Table~\ref{tab:parameter_1d}.

\begin{table}[htbp]

\centering
\caption{Network architectures and training parameters for the one-dimensional experiments.}
\label{tab:parameter_1d}

\small
\setlength{\tabcolsep}{4pt}
\renewcommand{\arraystretch}{1.05}

\begin{tabular}{@{}lll@{}}
\toprule
Parameter & Frequency-domain PINN ($u_1$) & FNO ($u_2$) \\
\midrule
\multicolumn{3}{@{}l}{\textit{Network architecture}}\\
Architecture & Fully connected network & Fourier neural operator\\
Inputs & $(k,t)$ & $(f,x,t)$\\
Outputs & $(\mathrm{Re}\,\hat u_1,\mathrm{Im}\,\hat u_1)$ & $g(x,t)$\\
Hidden layers & 5 & 4\\
Hidden width & 64 & 64\\
Activation & GELU & GELU\\
Fourier modes & -- & 16\\
Lifting layer & -- & $3\rightarrow64$\\
Projection layer & -- & $64\rightarrow128\rightarrow1$\\
\midrule
\multicolumn{3}{@{}l}{\textit{Training and discretization}}\\
Optimizer & AdamW & Adam\\
Learning rate & $3\times10^{-4}$ & $10^{-3}$\\
Weight decay & $10^{-6}$ & $10^{-6}$\\
Training epochs & 3000 & 3000\\
Sampling & Random Fourier collocation & Uniform space--time grid\\
Residual points & $B_{\mathrm{freq}}=512$ & --\\
Initial points & $B_{\mathrm{IC}}=512$ & --\\
Spatial grid points & -- & $S=200$\\
Time steps & -- & $M=80$\\
Frequency samples & $N_K=80$ & --\\
Maximum frequency & $K_{\max}=8$ & --\\
\bottomrule
\end{tabular}

\end{table}

Each of the first four problems is evaluated across ten fractional orders, $\alpha=0.2,0.4,\ldots,2.0$, with a separate network trained for each order, initial profile, and source. For the one-dimensional cases, we evaluate the full solution against the analytical value at the centers of 199 spatial cells and 80 time intervals; for the two-dimensional Gaussian benchmark, evaluation is performed at $63\times63$ spatial centers and 80 time midpoints. While the FNOs are trained on coarser lattices of 200 or $64\times64$ spatial nodes, their predictions are interpolated in space to match the evaluation grid, and the integrated source response is interpolated between adjacent time levels. In two dimensions, the FNO training grid includes the evaluation times but holds out the spatial cell centers. For these four problems, we report the MAE and RMSE of the fixed-source reconstruction in physical units.

In the 1D PINN + FNO framework, the initial Fourier amplitude defines the scale for the homogeneous output as well as its residual and initial-condition errors. Similarly, the mean absolute values on the training grid define the scales for the source, response, and increment rate. The Fourier PINN weights the equation and initial-condition losses by 10 and 100, respectively. The FNO weights the response loss by 1, and the rate, initial, and boundary terms by 0.1 each. Finally, time integration from zero enforces the initial response constraint.

We compare our method on these four problems with a single-network fPINN following the hybrid residual construction of Pang et al.~\cite{ref23}, a dual PINN, and a dual FNO. These baselines use unscaled fields and losses and retain their original coordinate maps. Specifically, the fPINN fits the physical-space residual of the full solution, with its 1D trial function exactly enforcing initial and endpoint values. In 1D, the dual PINN freezes its homogeneous Fourier PINN and fits a correction to the physical-space residual of the sum; in 2D, it fits separate homogeneous and forced physical-space networks. The dual FNO relies on component supervision. In 1D, the source labels for both the dual FNO and our proposed FNO are defined as the nodal manufactured solution minus the Fourier-inverted homogeneous reference. As a result, these methods utilize different amounts of reference information.

Regarding numerical discretization, the 1D physical-space PINNs use a symmetric weighted shifted Gr\"unwald difference (WSGD) scheme with zero exterior extension, incorporating 129 spatial nodes and 80 time intervals. We apply centered differencing for advection, along with limiting weights and forcing at $\alpha=1$. In 2D, the physical-space PINNs employ whole-space sinc collocation over a $64\times64$ window on $[-12,12]^2$. The 2D neural baselines are trained using 3,000 Adam updates per branch, whereas the proposed 2D solver combines Adam and L-BFGS and selects its FNO weights via validation error. All 2D neural runs are initialized with the same random seed \texttt{20260916}.

\FloatBarrier
\subsection{One-dimensional diffusion problem with a smooth solution}

Consider the following space-fractional diffusion problem
\begin{equation}
    \label{example_1}
\begin{cases}
\dfrac{\partial u(x,t)}{\partial t}
+(-\Delta)^{\alpha/2}u(x,t)
=f(x,t), \quad  x\in \Omega=(0,1),t\in(0,1], \\
u(x,0)=x^3(1-x)^3,\\
u(x,t)|_{x\in \mathbb{R}^{1}\backslash\Omega}=0.
\end{cases}
\end{equation}
Here, the diffusivity is set to $c=1$, and the source term is given by
\begin{align*}
f(x,t)
=&\frac{t+1}{2\cos(\pi\alpha/2)}
\Bigg[
\frac{\Gamma(4)}{\Gamma(4-\alpha)}
\left(x^{3-\alpha}+(1-x)^{3-\alpha}\right)-\frac{3\Gamma(5)}{\Gamma(5-\alpha)}
\left(x^{4-\alpha}+(1-x)^{4-\alpha}\right)
\\
&+\frac{3\Gamma(6)}{\Gamma(6-\alpha)}
\left(x^{5-\alpha}+(1-x)^{5-\alpha}\right)-\frac{\Gamma(7)}{\Gamma(7-\alpha)}
\left(x^{6-\alpha}+(1-x)^{6-\alpha}\right)
\Bigg]+x^3(1-x)^3 .
\end{align*}
The exact solution is
\begin{align*}
	u(x,t)=x^3(1-x)^3(t+1).
\end{align*}
Because this exact solution is a smooth polynomial, we can isolate and examine the effects of the algorithmic parameters without interference from solution singularities or limited regularity.

A straightforward calculation reveals that the homogeneous component $u_1$ admits an analytical solution in Fourier space,
\[
    \widehat{u}_1(k,t)=e^{-|k|^\alpha t}\widehat{u}_1(k,0),
\]
where $\hat{u}_1$ is defined in~\eqref{eq:freq_pde}.

We obtain the reference for $u_1$ via numerical Fourier inversion of this analytical expression, and the reference for $u_2$ by subtracting this $u_1$ from the exact full solution. This construction enables the evaluation of errors in both individual components and their sum in the subsequent examples.

\begin{figure}[!htbp]
\centering
\includegraphics[width=0.49\linewidth]{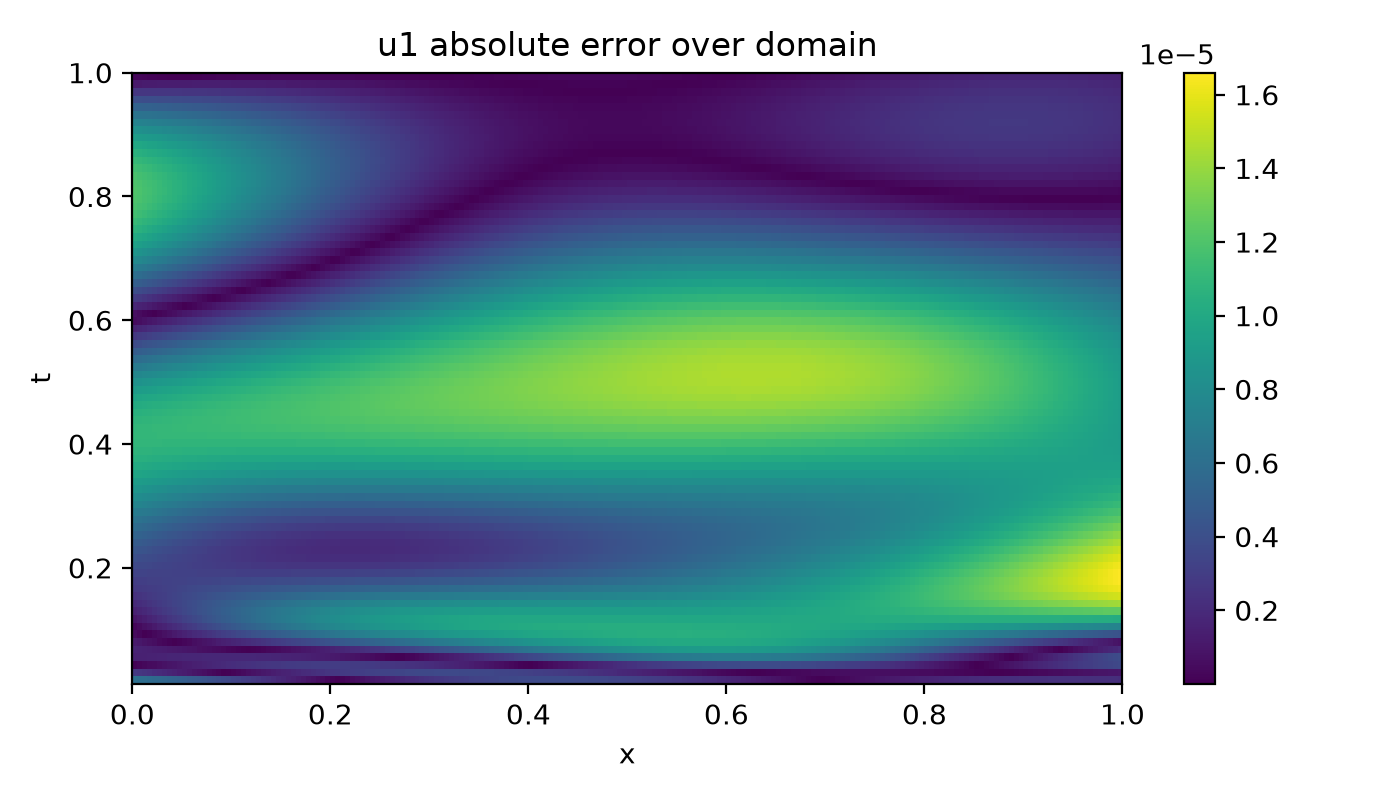}\hfill
\includegraphics[width=0.49\linewidth]{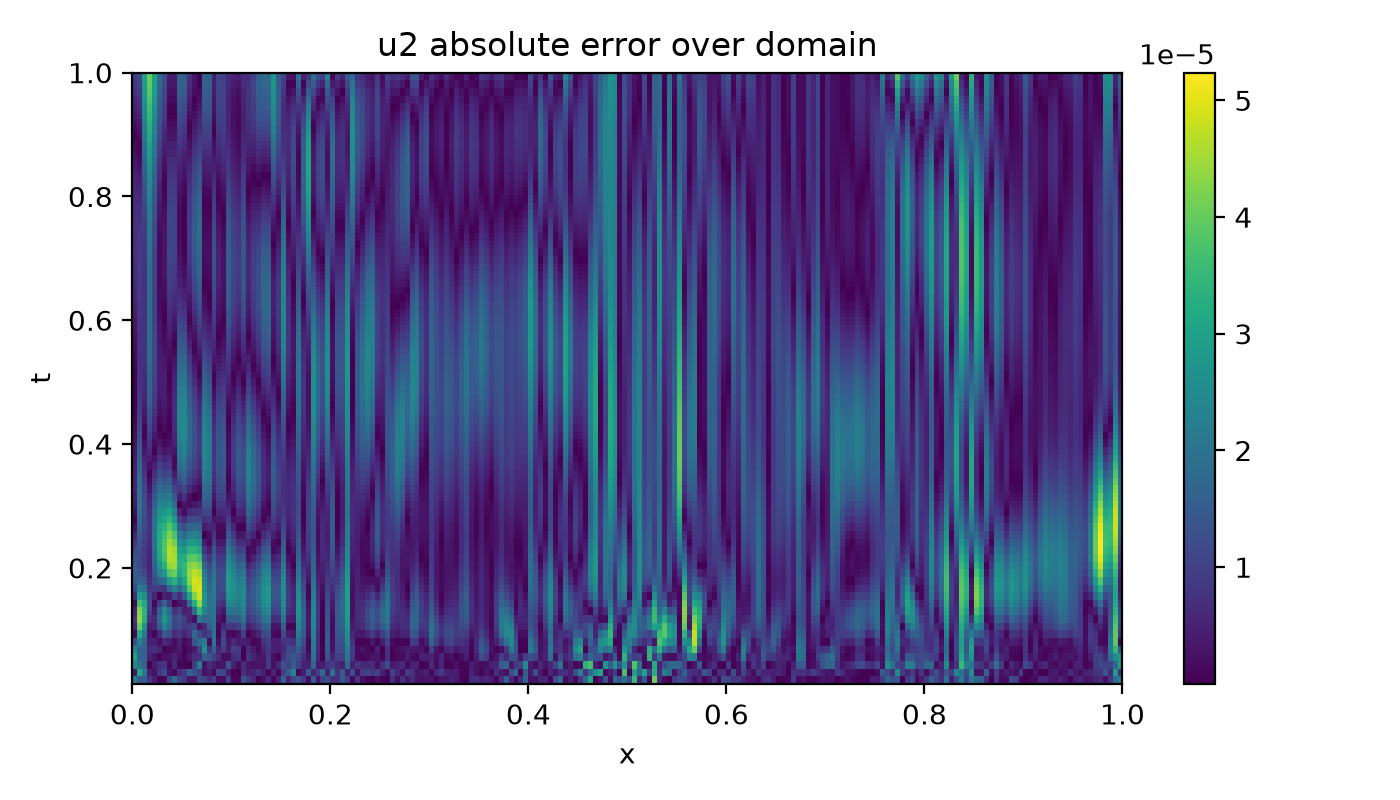}\par\smallskip
\includegraphics[width=0.49\linewidth]{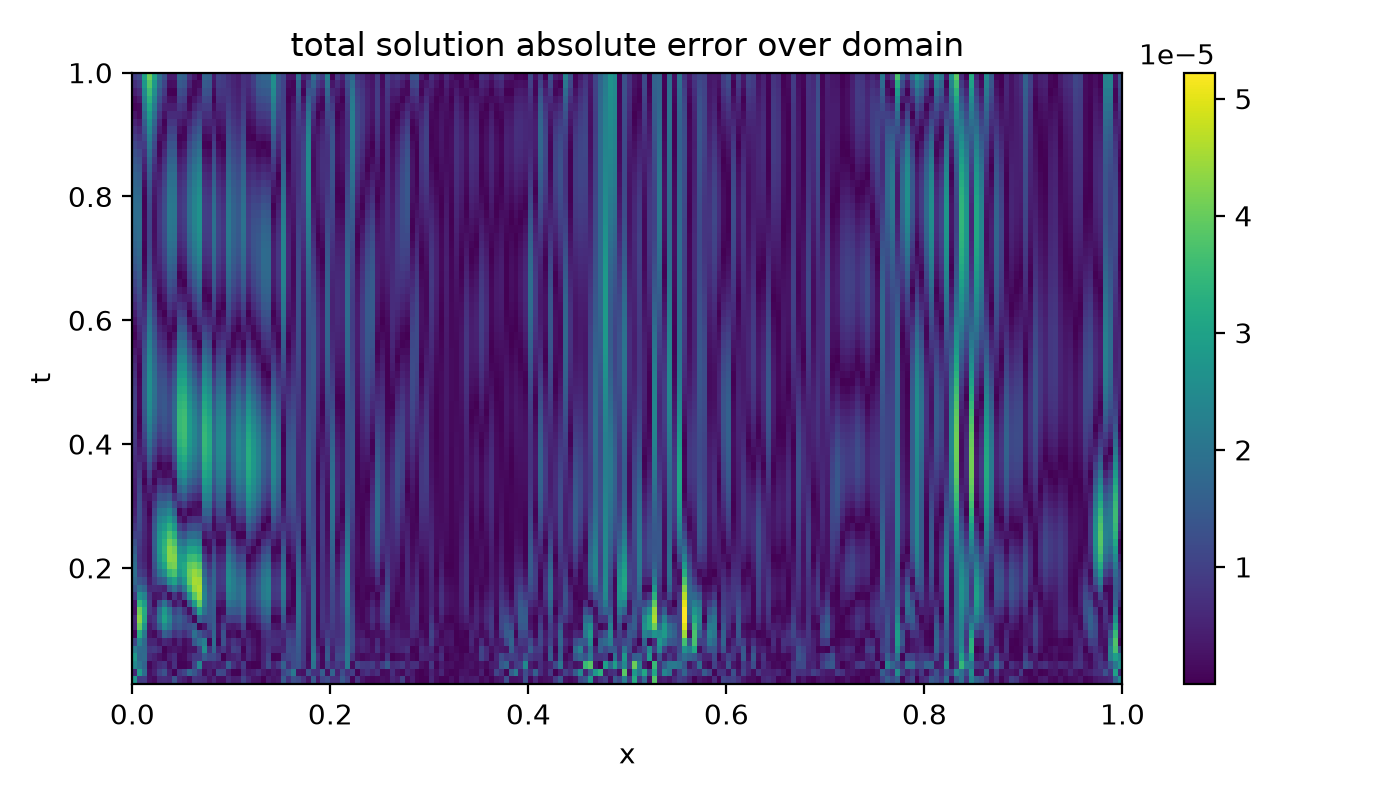}
\caption{Absolute errors in $u_1$ (upper left), $u_2$ (upper right) and the full solution $u$ (bottom) for problem~\eqref{example_1} at $\alpha=1.6$.}
\label{fig:ex1}
\end{figure}

\par\addvspace{0.65\baselineskip}\noindent\begin{minipage}{\linewidth}
\captionsetup{position=top,labelfont=bf,labelsep=period,hypcap=false}
\captionof{table}{Errors for the one-dimensional diffusion problem~\eqref{example_1} with a smooth exact solution.}\label{tab:ex1}
\begingroup\setlength{\parindent}{0pt}\ResultTableFont
\setlength{\tabcolsep}{\ResultColSep}\renewcommand{\arraystretch}{\ResultStretch}
\noindent\begin{tabularx}{\linewidth}{@{}l*{10}{>{\raggedleft\arraybackslash}X}@{}}\toprule
 & \multicolumn{2}{c}{$\alpha=0.2$} & \multicolumn{2}{c}{$\alpha=0.4$} & \multicolumn{2}{c}{$\alpha=0.6$} & \multicolumn{2}{c}{$\alpha=0.8$} & \multicolumn{2}{c}{$\alpha=1.0$} \\
\cmidrule(lr){2-3}\cmidrule(lr){4-5}\cmidrule(lr){6-7}\cmidrule(lr){8-9}\cmidrule(lr){10-11}
Method & MAE & RMSE & MAE & RMSE & MAE & RMSE & MAE & RMSE & MAE & RMSE \\\midrule
Our method & 58.68 & 72.19 & 43.39 & 58.70 & 29.82 & 47.00 & 19.56 & 37.55 & \textbf{12.66} & 30.03 \\
fPINN & 13.75 & 17.20 & 13.45 & 17.22 & \textbf{13.21} & \textbf{17.30} & \textbf{13.46} & \textbf{17.60} & 14.32 & \textbf{17.92} \\
Dual-branch PINN & 14.83 & 18.88 & 14.65 & 19.16 & 14.59 & 19.18 & 15.35 & 19.39 & 15.97 & 19.36 \\
Dual-branch FNO & \textbf{9.572} & \textbf{12.01} & \textbf{11.65} & \textbf{15.03} & 27.62 & 31.32 & 28.80 & 33.47 & 37.23 & 44.11 \\
\midrule\addlinespace[1pt]
 & \multicolumn{2}{c}{$\alpha=1.2$} & \multicolumn{2}{c}{$\alpha=1.4$} & \multicolumn{2}{c}{$\alpha=1.6$} & \multicolumn{2}{c}{$\alpha=1.8$} & \multicolumn{2}{c}{$\alpha=2.0$} \\
\cmidrule(lr){2-3}\cmidrule(lr){4-5}\cmidrule(lr){6-7}\cmidrule(lr){8-9}\cmidrule(lr){10-11}
Method & MAE & RMSE & MAE & RMSE & MAE & RMSE & MAE & RMSE & MAE & RMSE \\\midrule
Our method & \textbf{8.276} & 24.07 & \textbf{5.548} & 19.35 & \textbf{4.074} & \textbf{15.69} & \textbf{3.208} & \textbf{12.99} & \textbf{2.770} & 11.33 \\
fPINN & 13.98 & \textbf{16.67} & 12.09 & 15.14 & 17.69 & 22.60 & 26.13 & 33.73 & 7.170 & 8.893 \\
Dual-branch PINN & 16.04 & 19.19 & 16.83 & 20.79 & 20.66 & 27.11 & 27.16 & 34.97 & 6.886 & \textbf{8.539} \\
Dual-branch FNO & 23.77 & 29.14 & 10.22 & \textbf{14.68} & 15.64 & 21.08 & 16.38 & 24.59 & 41.24 & 52.47 \\
\bottomrule\end{tabularx}\par
\vspace{3pt}{\ResultNoteFont\raggedright Multiply each entry by $10^{-5}$ to obtain the error in the full solution space.\quad Bold values indicate the minimum in each column.\par}
\endgroup

\par\vspace{0.9\baselineskip}\noindent
Table~\ref{tab:ex1} summarizes the MAE and RMSE for all methods across different fractional orders for the 1D smooth diffusion problem, while Figure~\ref{fig:ex1} visualizes the absolute errors of $u_1$, $u_2$, and the full solution $u$ at $\alpha=1.6$. As the fractional order $\alpha$ increases, both the MAE and RMSE of our proposed method exhibit a consistent decreasing trend. At the lowest orders, the dual-branch FNO achieves the smallest errors on both metrics, whereas the fPINN performs best at the next few orders. Beyond the middle of the tested range, our method consistently yields the lowest MAE and achieves the lowest RMSE at several higher orders. Interestingly, at the highest order ($\alpha=2.0$), the dual-branch PINN attains the lowest RMSE, demonstrating that the two metrics can favor different methods at the same fractional order. Overall, our method achieves the minimum value in 8 out of the 20 comparisons.
\par
\end{minipage}\par\addvspace{0.65\baselineskip}

\FloatBarrier
\subsection{Fractional diffusion augmented with advection}

We now extend the fractional diffusion equation by incorporating an advection term
\begin{equation}
    \label{example_2}
\begin{cases}
\dfrac{\partial u(x,t)}{\partial t}
+(-\Delta)^{\alpha/2}u(x,t)+\partial_x u(x,t)
=f(x,t), \quad  x\in \Omega=(0,1),t\in(0,1], \\
u(x,0)=x^3(1-x)^3,\\
u(x,t)|_{x\in \mathbb{R}^{1}\backslash\Omega}=0,
\end{cases}
\end{equation}
with the advection velocity $\nu=1$ and source
\begin{align*}
f(x,t)
=&\frac{t+1}{2\cos(\pi\alpha/2)}
\Bigg[
\frac{\Gamma(4)}{\Gamma(4-\alpha)}
\left(x^{3-\alpha}+(1-x)^{3-\alpha}\right)-\frac{3\Gamma(5)}{\Gamma(5-\alpha)}
\left(x^{4-\alpha}+(1-x)^{4-\alpha}\right)
\\
&+\frac{3\Gamma(6)}{\Gamma(6-\alpha)}
\left(x^{5-\alpha}+(1-x)^{5-\alpha}\right)-\frac{\Gamma(7)}{\Gamma(7-\alpha)}
\left(x^{6-\alpha}+(1-x)^{6-\alpha}\right)
\Bigg]\\
&+x^3(1-x)^3 + (t+1)[3x^2(1-x)^3-3x^3(1-x)^2].
\end{align*}
The exact solution remains unchanged:
\begin{equation}
	u(x,t)=x^3(1-x)^3(t+1).
\end{equation}

\begin{figure}[!htbp]
\centering
\includegraphics[width=0.49\linewidth]{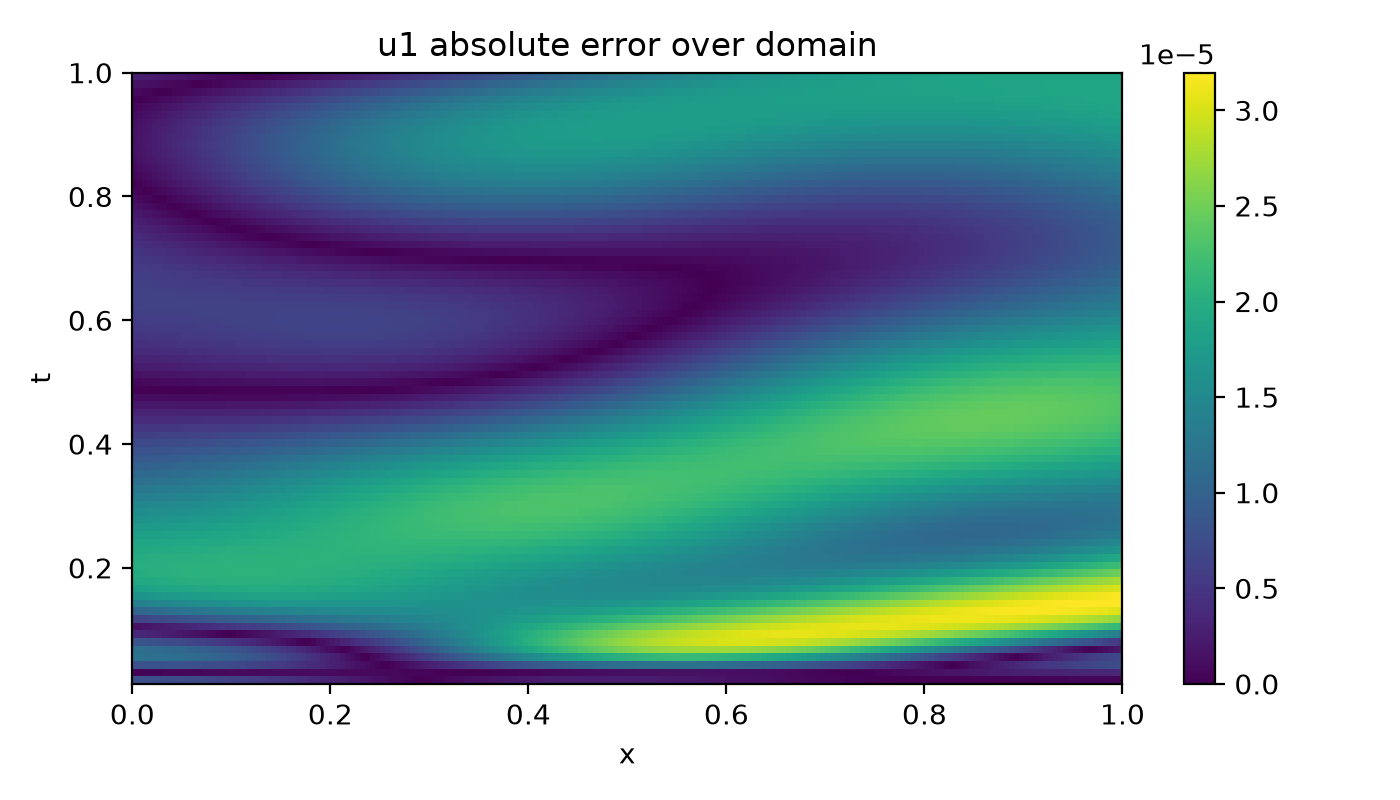}\hfill
\includegraphics[width=0.49\linewidth]{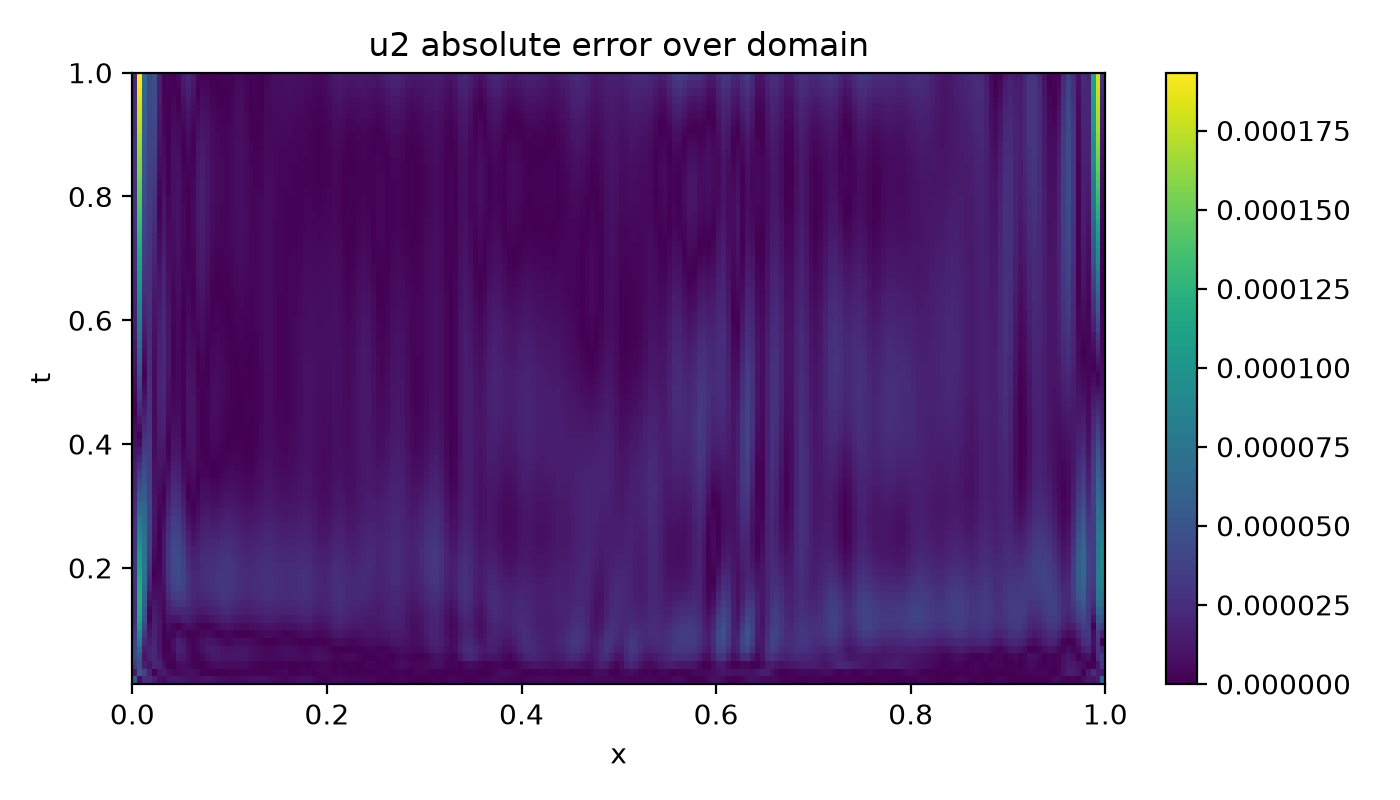}\par\smallskip
\includegraphics[width=0.49\linewidth]{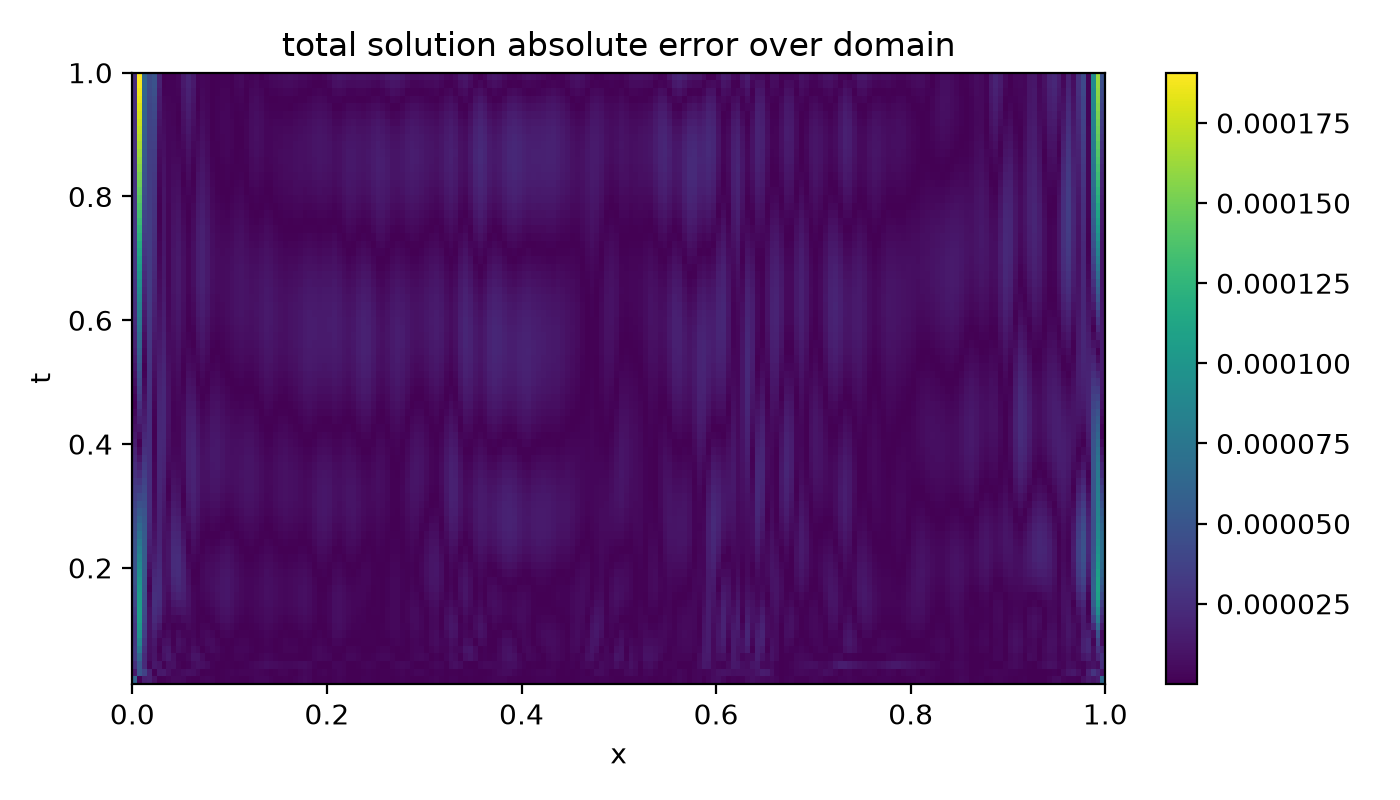}
\caption{Absolute errors in $u_1$ (upper left), $u_2$ (upper right) and the full solution $u$ (bottom) for the advection--diffusion problem~\eqref{example_2}.}
\label{fig:ex2}
\end{figure}

The inclusion of the advection term introduces an imaginary Fourier multiplier, which alters the phase of the solution in the frequency domain. Table~\ref{tab:ex2} reports the full-solution errors, while Figure~\ref{fig:ex2} visualizes the corresponding error fields for this advection--diffusion experiment.

\par\addvspace{0.65\baselineskip}\noindent\begin{minipage}{\linewidth}
\captionsetup{position=top,labelfont=bf,labelsep=period,hypcap=false}
\captionof{table}{Errors for the one-dimensional advection--diffusion problem~\eqref{example_2}.}\label{tab:ex2}
\begingroup\setlength{\parindent}{0pt}\ResultTableFont
\setlength{\tabcolsep}{\ResultColSep}\renewcommand{\arraystretch}{\ResultStretch}
\noindent\begin{tabularx}{\linewidth}{@{}l*{10}{>{\raggedleft\arraybackslash}X}@{}}\toprule
 & \multicolumn{2}{c}{$\alpha=0.2$} & \multicolumn{2}{c}{$\alpha=0.4$} & \multicolumn{2}{c}{$\alpha=0.6$} & \multicolumn{2}{c}{$\alpha=0.8$} & \multicolumn{2}{c}{$\alpha=1.0$} \\
\cmidrule(lr){2-3}\cmidrule(lr){4-5}\cmidrule(lr){6-7}\cmidrule(lr){8-9}\cmidrule(lr){10-11}
Method & MAE & RMSE & MAE & RMSE & MAE & RMSE & MAE & RMSE & MAE & RMSE \\\midrule
Our method & 52.53 & 67.78 & 40.08 & 56.59 & 28.44 & 46.18 & 19.16 & 37.15 & 12.66 & 29.78 \\
fPINN & \textbf{12.78} & 17.22 & \textbf{12.47} & 16.73 & \textbf{12.04} & \textbf{16.11} & \textbf{11.69} & \textbf{15.46} & \textbf{11.85} & \textbf{15.24} \\
Dual-branch PINN & 12.93 & \textbf{16.07} & 13.23 & \textbf{16.29} & 13.76 & 16.77 & 14.93 & 17.87 & 15.25 & 18.17 \\
Dual-branch FNO & 15.96 & 23.52 & 16.02 & 22.20 & 22.77 & 27.11 & 28.02 & 33.26 & 44.95 & 52.35 \\
\midrule\addlinespace[1pt]
 & \multicolumn{2}{c}{$\alpha=1.2$} & \multicolumn{2}{c}{$\alpha=1.4$} & \multicolumn{2}{c}{$\alpha=1.6$} & \multicolumn{2}{c}{$\alpha=1.8$} & \multicolumn{2}{c}{$\alpha=2.0$} \\
\cmidrule(lr){2-3}\cmidrule(lr){4-5}\cmidrule(lr){6-7}\cmidrule(lr){8-9}\cmidrule(lr){10-11}
Method & MAE & RMSE & MAE & RMSE & MAE & RMSE & MAE & RMSE & MAE & RMSE \\\midrule
Our method & \textbf{8.431} & 23.90 & \textbf{5.988} & 19.28 & \textbf{4.481} & \textbf{15.72} & \textbf{3.491} & \textbf{13.13} & \textbf{3.424} & 11.45 \\
fPINN & 12.90 & \textbf{15.63} & 13.22 & \textbf{16.21} & 18.73 & 23.78 & 27.03 & 34.65 & 7.240 & \textbf{8.945} \\
Dual-branch PINN & 15.43 & 18.36 & 16.98 & 20.73 & 22.11 & 28.03 & 28.68 & 36.93 & 7.491 & 9.196 \\
Dual-branch FNO & 23.03 & 28.64 & 12.35 & 16.29 & 15.34 & 22.05 & 15.56 & 23.88 & 18.37 & 27.75 \\
\bottomrule\end{tabularx}\par
\vspace{3pt}{\ResultNoteFont\raggedright Multiply each entry by $10^{-5}$ to obtain the error in the full solution space.\quad Bold values indicate the minimum in each column.\par}
\endgroup

\par\vspace{0.9\baselineskip}\noindent
Table~\ref{tab:ex2} details the error comparison for the advection--diffusion case, and Figure~\ref{fig:ex2} provides the corresponding error fields. As the fractional order increases, both the MAE and RMSE of the full solution reconstructed by our method exhibit a decreasing trend. The fPINN achieves the lowest MAE across the lower half of the tested range. Conversely, in the upper half, our method not only secures the lowest MAE but also attains the lowest RMSE at several orders. Although the fPINN yields a smaller RMSE at the highest order, the advantage of our method at higher orders remains more robust in terms of MAE. Ultimately, our method achieves the minimum value in 7 out of the 20 comparisons.
\par
\end{minipage}\par\addvspace{0.65\baselineskip}

\FloatBarrier

\Needspace{10\baselineskip}
\subsection{One-dimensional diffusion problem with limited solution regularity}

To assess the sensitivity of our method to limited regularity, we consider the following problem
\begin{equation}\label{example_3}
\begin{cases}
\dfrac{\partial u(x,t)}{\partial t}
+(-\Delta)^{\alpha/2}u(x,t)
=f(x,t),  \quad x\in\Omega=(-1,1) ,t \in (0,1],\\
u(x,0)=g(x),\\
u(x,t)|_{x\in \mathbb{R}^{1}\backslash\Omega}=0,
\end{cases}
\end{equation}
where the initial profile is given by
\begin{equation}
g(x)=
\frac{2^{-\alpha}\Gamma(\frac{1}{2})}
{\Gamma(\frac{1}{2}+\frac{\alpha}{2})\Gamma(1+\frac{\alpha}{2})}
(1-x^2)^{\alpha/2}.
\end{equation}
The corresponding analytical solution is
\begin{equation}
u(x,t)=(t+1)g(x).
\end{equation}
The initial profile $g(x)$ is a classical construction for the integral fractional Laplacian with zero exterior data~\cite{ref6}, satisfying
\begin{align}
(-\Delta)^{\alpha/2}g(x)=1.
\end{align}

Substitution of these expressions into the evolution equation yields the source term
\[
f(x,t)=g(x)+(t+1).
\]

\begin{figure}[!htbp]
\centering
\includegraphics[width=0.49\linewidth]{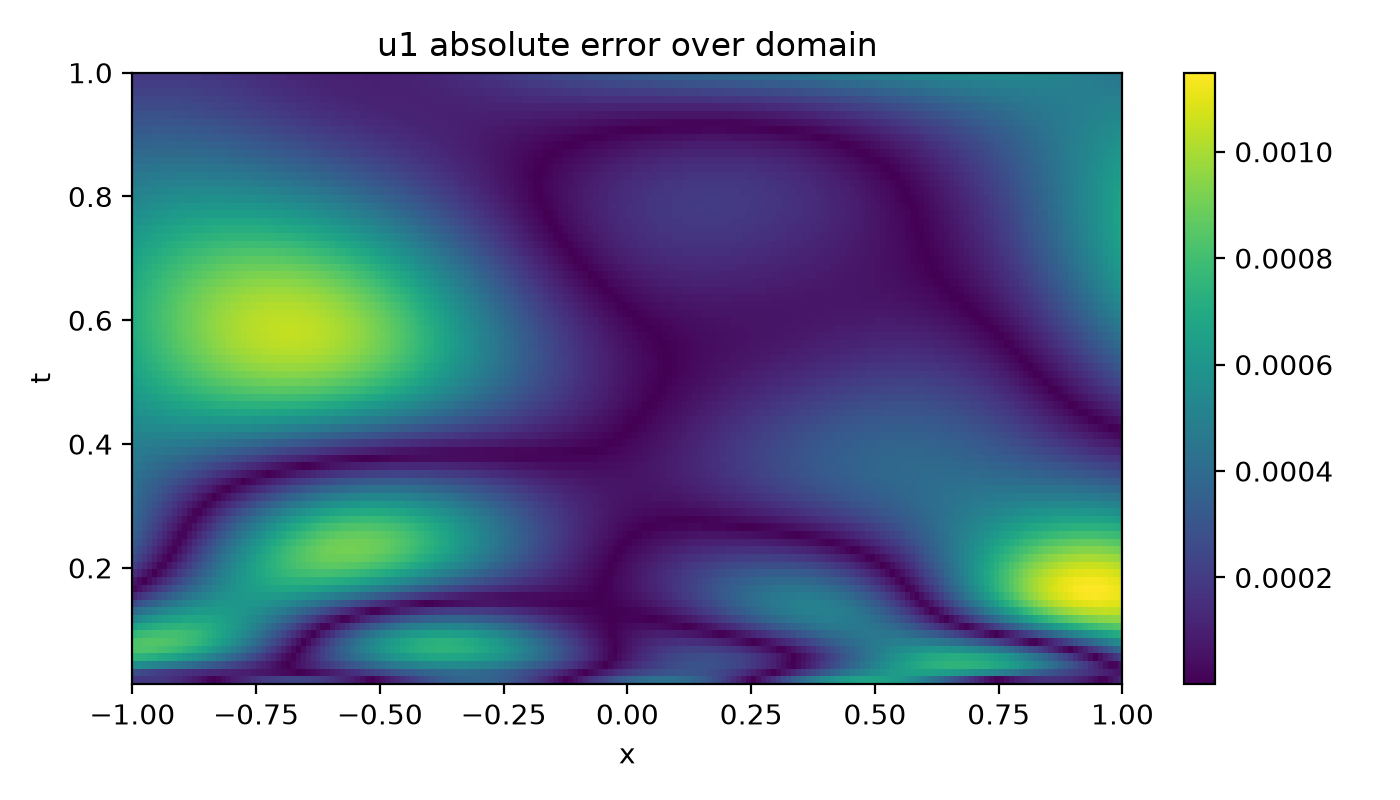}\hfill
\includegraphics[width=0.49\linewidth]{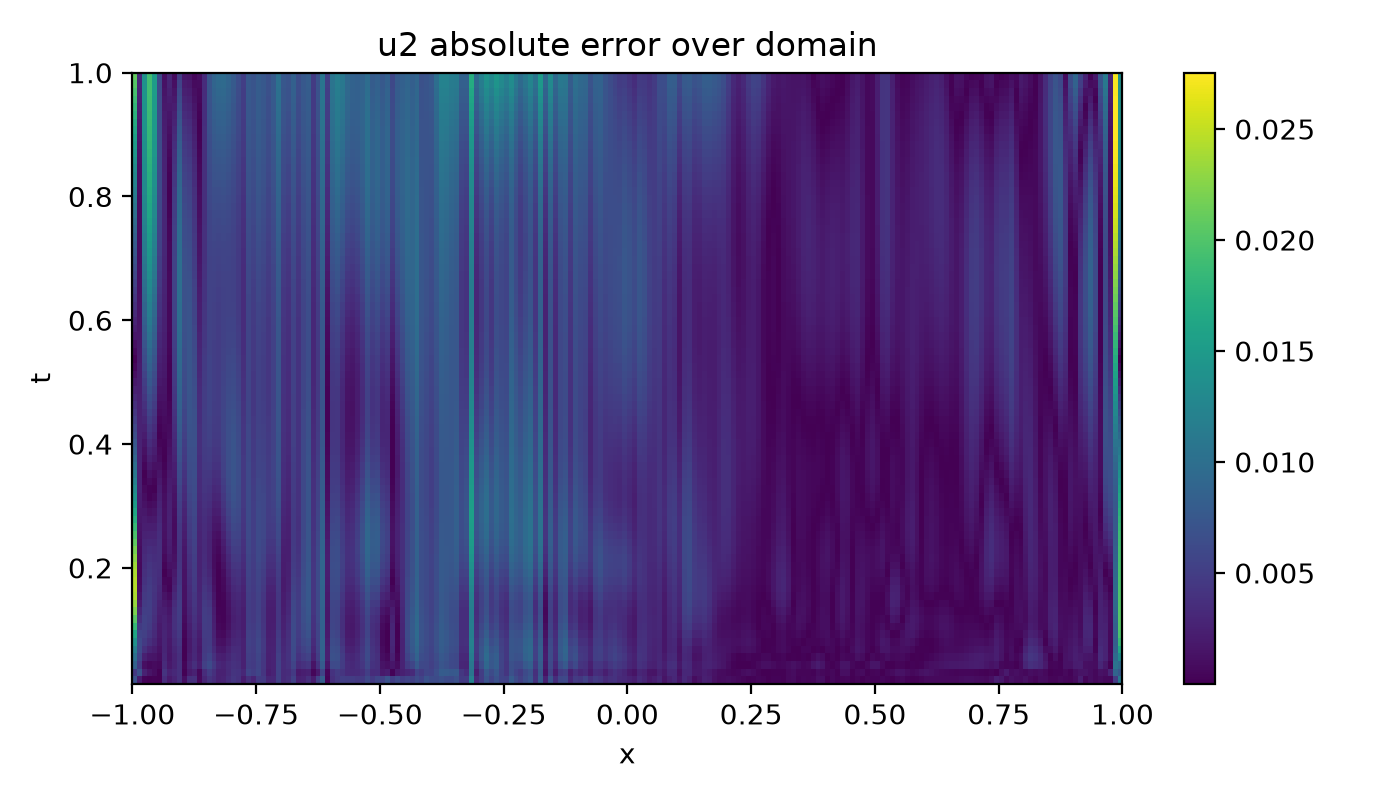}\par\smallskip
\includegraphics[width=0.49\linewidth]{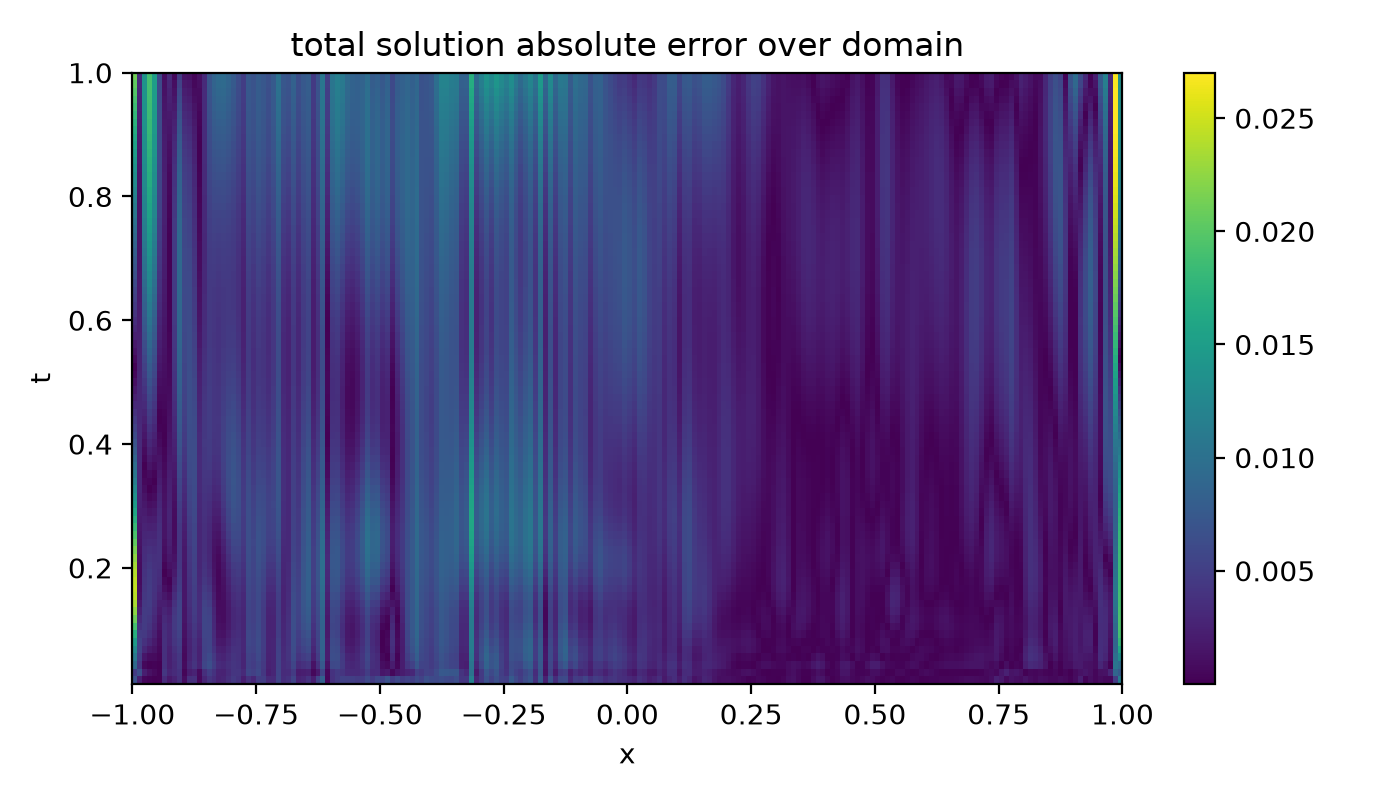}
\caption{Absolute errors in $u_1$ (upper left), $u_2$ (upper right), and $u$ (bottom) for problem~\eqref{example_3} with limited solution regularity.}
\label{fig:ex3}
\end{figure}

The fractional power in the boundary behavior renders this example a stringent test for methods handling solutions of limited regularity. Figure~\ref{fig:ex3} illustrates the error fields for the original run, while Table~\ref{tab:ex3} compares the performance of all solvers on a common grid.

\par\addvspace{0.65\baselineskip}\noindent\begin{minipage}{\linewidth}
\captionsetup{position=top,labelfont=bf,labelsep=period,hypcap=false}
\captionof{table}{Errors for the one-dimensional diffusion problem~\eqref{example_3} with limited solution regularity.}\label{tab:ex3}
\begingroup\setlength{\parindent}{0pt}\ResultTableFont
\setlength{\tabcolsep}{\ResultColSep}\renewcommand{\arraystretch}{\ResultStretch}
\noindent\begin{tabularx}{\linewidth}{@{}l*{10}{>{\raggedleft\arraybackslash}X}@{}}\toprule
 & \multicolumn{2}{c}{$\alpha=0.2$} & \multicolumn{2}{c}{$\alpha=0.4$} & \multicolumn{2}{c}{$\alpha=0.6$} & \multicolumn{2}{c}{$\alpha=0.8$} & \multicolumn{2}{c}{$\alpha=1.0$} \\
\cmidrule(lr){2-3}\cmidrule(lr){4-5}\cmidrule(lr){6-7}\cmidrule(lr){8-9}\cmidrule(lr){10-11}
Method & MAE & RMSE & MAE & RMSE & MAE & RMSE & MAE & RMSE & MAE & RMSE \\\midrule
Our method & 33.15 & 70.34 & 20.42 & 41.60 & 12.31 & 24.84 & 7.432 & 15.18 & \textbf{4.425} & 9.358 \\
fPINN & 11.93 & \textbf{50.52} & 10.41 & 31.55 & 9.622 & 19.41 & 9.346 & 13.21 & 8.042 & 9.648 \\
Dual-branch PINN & 14.75 & 55.06 & 13.21 & 37.04 & 13.35 & 25.54 & 16.10 & 21.58 & 24.89 & 29.17 \\
Dual-branch FNO & \textbf{10.09} & 51.53 & \textbf{4.888} & \textbf{28.06} & \textbf{4.044} & \textbf{17.00} & \textbf{1.927} & \textbf{9.409} & 5.764 & \textbf{8.719} \\
\midrule\addlinespace[1pt]
 & \multicolumn{2}{c}{$\alpha=1.2$} & \multicolumn{2}{c}{$\alpha=1.4$} & \multicolumn{2}{c}{$\alpha=1.6$} & \multicolumn{2}{c}{$\alpha=1.8$} & \multicolumn{2}{c}{$\alpha=2.0$} \\
\cmidrule(lr){2-3}\cmidrule(lr){4-5}\cmidrule(lr){6-7}\cmidrule(lr){8-9}\cmidrule(lr){10-11}
Method & MAE & RMSE & MAE & RMSE & MAE & RMSE & MAE & RMSE & MAE & RMSE \\\midrule
Our method & \textbf{2.540} & \textbf{5.828} & \textbf{1.609} & \textbf{3.765} & \textbf{1.322} & \textbf{2.600} & \textbf{1.082} & \textbf{1.820} & 1.261 & 1.771 \\
fPINN & 6.151 & 7.017 & 7.726 & 8.725 & 9.121 & 10.15 & 7.503 & 8.432 & \textbf{0.07121} & \textbf{0.09098} \\
Dual-branch PINN & 38.15 & 42.83 & 50.99 & 57.79 & 45.49 & 52.60 & 8.510 & 9.804 & 0.4369 & 0.5887 \\
Dual-branch FNO & 4.865 & 5.903 & 4.447 & 5.937 & 2.772 & 4.640 & 4.813 & 5.666 & 1.310 & 1.911 \\
\bottomrule\end{tabularx}\par
\vspace{3pt}{\ResultNoteFont\raggedright Multiply each entry by $10^{-3}$ to obtain the error in the full solution space.\quad Bold values indicate the minimum in each column.\par}
\endgroup

\par\vspace{0.9\baselineskip}\noindent
For this problem with limited regularity near the boundary, the MAE of our method initially decreases as the fractional order increases but rises slightly at the highest order, whereas its RMSE decreases monotonically across the entire range. While the dual-branch FNO achieves the lowest MAE and RMSE at most of the lower orders, our method outperforms it on both metrics over a consecutive span of intermediate-to-high orders. However, at the highest order, the fPINN yields the lowest values for both measures. Overall, our method achieves the minimum value in 9 out of the 20 comparisons.
\par
\end{minipage}\par\addvspace{0.65\baselineskip}

\FloatBarrier

\subsection{Two-dimensional fractional diffusion problem}\label{sec:gaussian}

The extension to two spatial dimensions is illustrated by the fractional diffusion problem
\begin{equation}\label{example_4}
\begin{cases}
\dfrac{\partial u(\bm{x},t)}{\partial t}
+(-\Delta)^{\alpha/2}u(\bm{x},t)
=f(\bm{x},t), \quad \bm{x}\in \mathbb{R}^{2},t\in(0,1],\\
u(\bm{x},0)=\exp(-|\bm{x}|^2/2),
\end{cases}
\end{equation}
where $\bm{x}=(x,y)$ denotes the spatial coordinate. By prescribing a two-dimensional Gaussian initial profile, the source term is constructed such that the exact solution is given by
\begin{align*}
    u(\bm{x},t)=(t+1)\exp(-|\bm{x}|^2/2).
\end{align*}
Substituting this exact solution into Eq. \eqref{example_4} yields the corresponding source term
\begin{equation}
f(\bm{x},t)
=
e^{-r^2/2}
+
(t+1)
\int_0^\infty
k^{\alpha+1}e^{-k^2/2}J_0(kr)\,dk,
\end{equation}
where $r=|\bm{x}|$ and $J_0$ is the Bessel function of the first kind of order zero.

The two-dimensional networks retain the basic architecture of the one-dimensional experiments. The frequency-domain PINN input now expands from \((k,t)\) to \((k_x,k_y,t)\), and the FNO input changes from \((f,x,t)\) to \((f,x,y,t)\). The specific settings for this example are summarized in Table~\ref{tab:parameter_2d}.

\begin{table}[!htbp]
\centering
\caption{Network and discretization parameters for the two-dimensional experiment.}
\label{tab:parameter_2d}

\small\renewcommand{\arraystretch}{0.95}
\begin{tabular}{ccc}
\toprule
Parameter & PINN ($u_1$) & FNO ($u_2$)
\\
\midrule

Inputs
& $(k_x,k_y,t)$
& $(f,x,y,t)$
\\

Outputs
& $(a_\theta,b_\theta)$
& $g(x,y,t)$
\\

Residual points (Adam / L-BFGS)
& $4096\,/\,8192$
& -
\\

Initial condition
& Enforced by construction
& -
\\

Boundary-condition points
& 0
& -
\\

Spatial grid
& -
& $64\times64$
\\

Time steps
& -
& $M=80$
\\

Frequency cutoff
& $K_{\max}=8$
& -
\\

Inverse Fourier quadrature
& $96\times96$ points
& -
\\

\bottomrule
\end{tabular}

\end{table}

\begin{figure}[htbp]

\centering

\includegraphics[width=\linewidth]{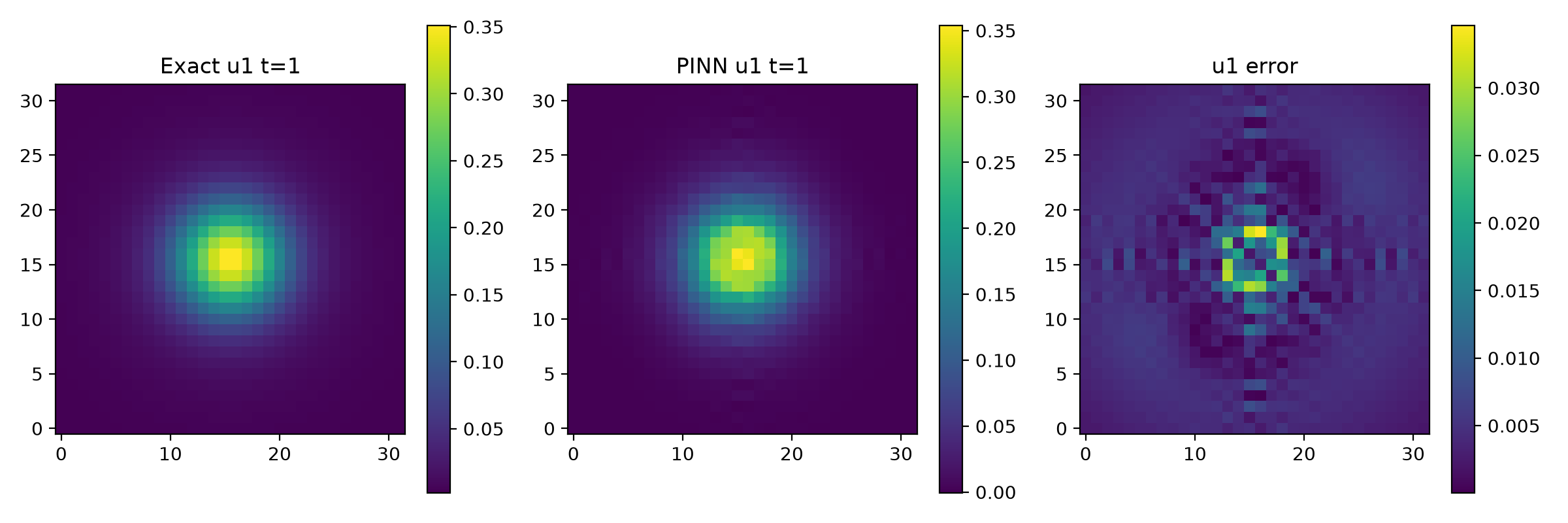}

\includegraphics[width=\linewidth]{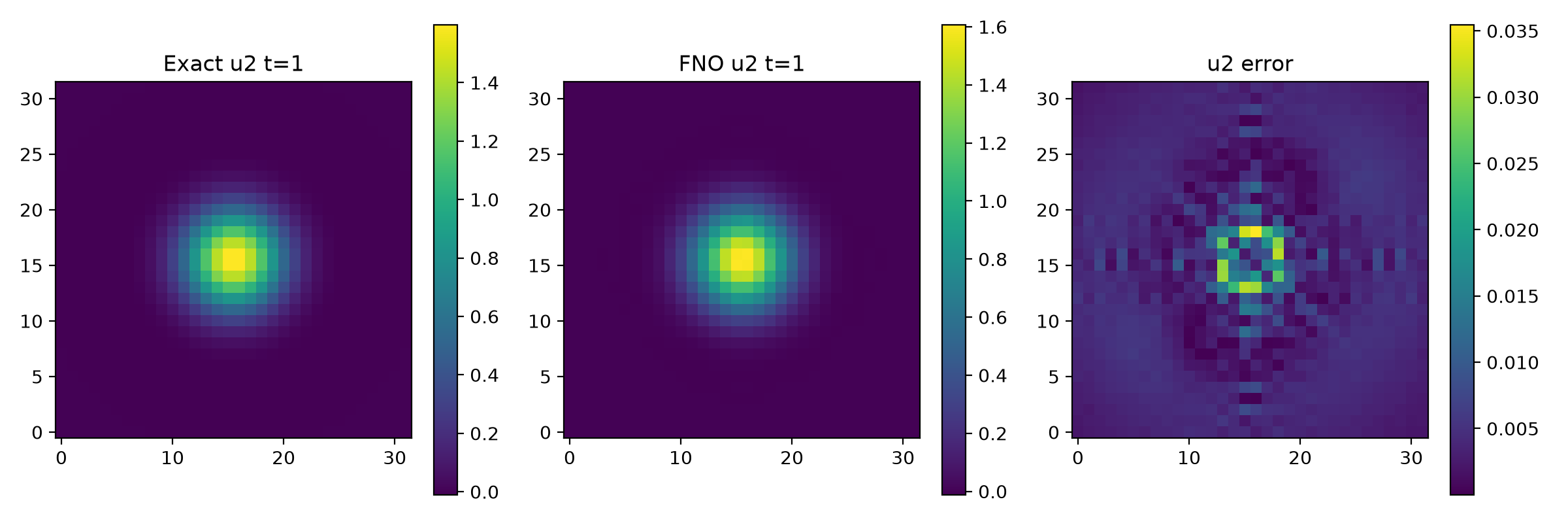}

\includegraphics[width=\linewidth]{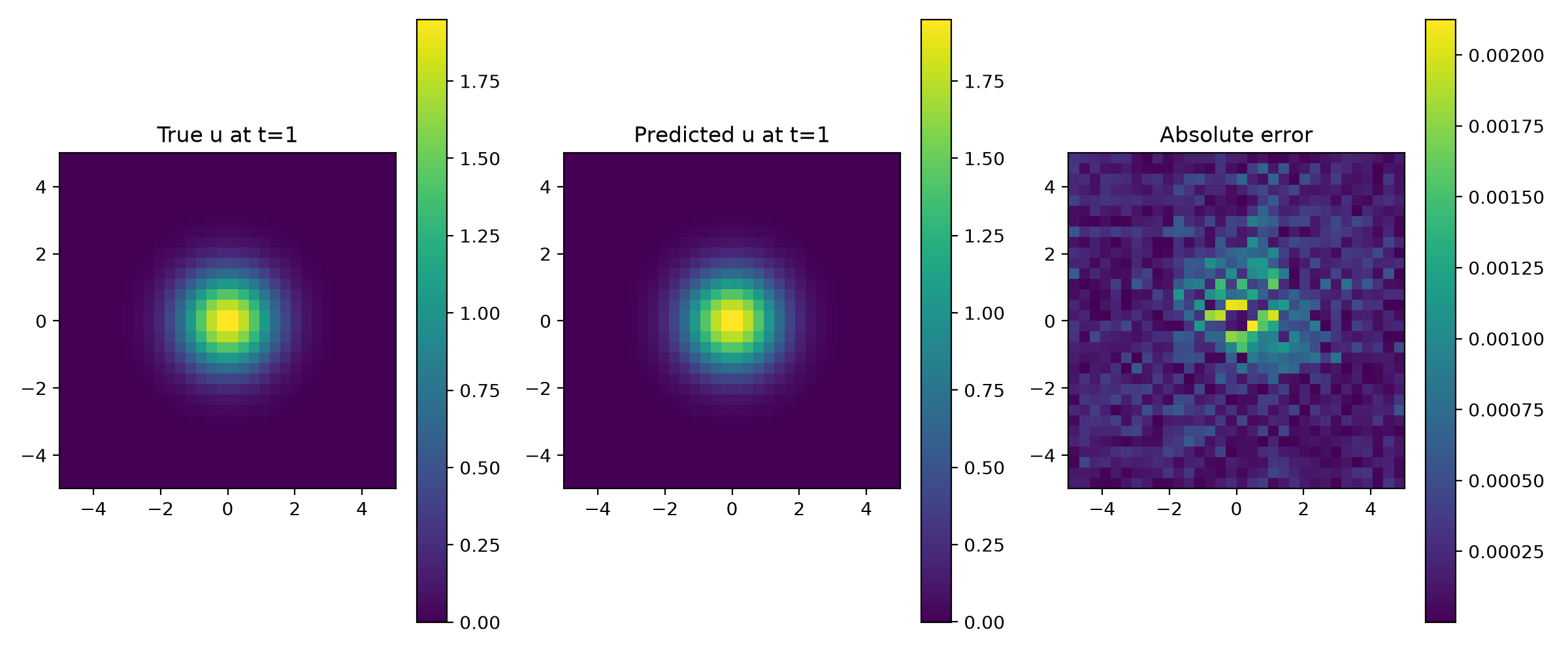}

\caption{Two-dimensional fractional diffusion problem~\eqref{example_4} at $t=1$. Rows show $u_1$, $u_2$, and the full solution $u$. Columns display the reference solution, the predicted result, and the absolute error.}

\label{fig:ex4}

\end{figure}

\par\addvspace{0.65\baselineskip}\noindent\begin{minipage}{\linewidth}
\captionsetup{position=top,labelfont=bf,labelsep=period,hypcap=false}
\captionof{table}{Errors for the two-dimensional diffusion problem~\eqref{example_4} with Gaussian initial data.}\label{tab:ex4}
\begingroup\setlength{\parindent}{0pt}\ResultTableFont
\setlength{\tabcolsep}{\ResultColSep}\renewcommand{\arraystretch}{\ResultStretch}
\noindent\begin{tabularx}{\linewidth}{@{}l*{10}{>{\raggedleft\arraybackslash}X}@{}}\toprule
 & \multicolumn{2}{c}{$\alpha=0.2$} & \multicolumn{2}{c}{$\alpha=0.4$} & \multicolumn{2}{c}{$\alpha=0.6$} & \multicolumn{2}{c}{$\alpha=0.8$} & \multicolumn{2}{c}{$\alpha=1.0$} \\
\cmidrule(lr){2-3}\cmidrule(lr){4-5}\cmidrule(lr){6-7}\cmidrule(lr){8-9}\cmidrule(lr){10-11}
Method & MAE & RMSE & MAE & RMSE & MAE & RMSE & MAE & RMSE & MAE & RMSE \\\midrule
Our method & \textbf{3.107} & \textbf{8.070} & \textbf{3.090} & \textbf{8.197} & \textbf{3.201} & \textbf{8.242} & \textbf{3.082} & \textbf{8.530} & \textbf{3.322} & \textbf{8.917} \\
fPINN & 13.56 & 18.87 & 11.52 & 16.00 & 12.02 & 16.94 & 12.13 & 16.85 & 11.34 & 15.46 \\
Dual-branch PINN & 15.87 & 25.40 & 17.97 & 28.37 & 15.96 & 23.88 & 13.43 & 20.07 & 11.75 & 17.46 \\
Dual-branch FNO & 4.469 & 11.29 & 4.323 & 11.11 & 4.268 & 10.97 & 4.389 & 10.99 & 4.732 & 11.25 \\
\midrule\addlinespace[1pt]
 & \multicolumn{2}{c}{$\alpha=1.2$} & \multicolumn{2}{c}{$\alpha=1.4$} & \multicolumn{2}{c}{$\alpha=1.6$} & \multicolumn{2}{c}{$\alpha=1.8$} & \multicolumn{2}{c}{$\alpha=2.0$} \\
\cmidrule(lr){2-3}\cmidrule(lr){4-5}\cmidrule(lr){6-7}\cmidrule(lr){8-9}\cmidrule(lr){10-11}
Method & MAE & RMSE & MAE & RMSE & MAE & RMSE & MAE & RMSE & MAE & RMSE \\\midrule
Our method & \textbf{3.350} & \textbf{9.021} & \textbf{3.415} & \textbf{9.255} & \textbf{3.626} & \textbf{9.483} & \textbf{4.155} & \textbf{9.739} & \textbf{3.942} & \textbf{9.821} \\
fPINN & 10.25 & 13.69 & 10.02 & 13.16 & 9.722 & 12.64 & 9.675 & 12.48 & 9.405 & 12.06 \\
Dual-branch PINN & 12.92 & 17.36 & 13.97 & 19.22 & 13.98 & 19.48 & 15.56 & 21.27 & 17.76 & 23.58 \\
Dual-branch FNO & 5.250 & 11.84 & 5.724 & 12.48 & 6.028 & 12.77 & 6.281 & 12.86 & 6.460 & 12.83 \\
\bottomrule\end{tabularx}\par
\vspace{3pt}{\ResultNoteFont\raggedright Multiply each entry by $10^{-4}$ to obtain the error in the full solution space. Bold values indicate the minimum in each column.\par}
\endgroup

\par\vspace{0.9\baselineskip}\noindent
Figure~\ref{fig:ex4} visualizes the two solution components and their sum at $t=1$ for this experiment, while Table~\ref{tab:ex4} compares the full-solution errors across the four methods. For this two-dimensional diffusion problem with Gaussian initial data, the MAE of our method fluctuates with the fractional order, whereas its RMSE increases steadily---generally leading to larger MAE values at higher orders. Notably, for both metrics, the maximum error of our method across all tested orders remains lower than the minimum error achieved by any baseline method. Consequently, for the prescribed initial data and source, our method consistently provides a more accurate reconstruction of the full solution throughout the entire tested range, attaining the minimum value in all 20 comparisons.
\par
\end{minipage}\par\addvspace{0.65\baselineskip}

\FloatBarrier

\Needspace{0.95\textheight}
\begingroup
\subsection{Two-dimensional fractional advection--diffusion in a rotating flow}
\label{sec:rotating}

In \eqref{eq:model}, we take $\alpha=1.5$, $c=0.32$ and a space- and time-dependent drift on $\R^2$,
\[
 b(x,y,t)=\frac{\pi}{3}(1+t)(-y,x),\qquad 0<t\leq 1.
\]
The initial pulse is centered at $(2,0)$ and the source remains fixed at $(-1.75,0.25)$. We set
\[
\begin{aligned}
 u_0(x,y)&=\exp\!\left[-\frac12\left(\frac{(x-2)^2}{0.85^2}+\frac{y^2}{0.55^2}\right)\right],\\
 f(x,y)&=0.85\exp\!\left[-\frac{(x+1.75)^2+(y-0.25)^2}{2(0.50)^2}\right].
\end{aligned}
\]

Let $R_{\theta(t)}$ denote counterclockwise rotation through $\theta(t)=\pi(t+t^2/2)/3$. Since $\nabla\cdot b=0$ and the fractional Laplacian commutes with rotations, $v(\bm z,t)=u(R_{\theta(t)}\bm z,t)$ satisfies
\[
 \partial_t v+0.32(-\Delta)^{3/4}v=f(R_{\theta(t)}\bm z),\qquad v(\bm z,0)=u_0(\bm z).
\]
We train both branches in the rotating frame and map their sum back to the fixed coordinates. A fourth-order Runge--Kutta scheme provides the FNO with samples of $\partial_t v_2$ on a $64\times64$ grid, where $v_2$ is the response to the source with zero initial data. For comparison, we solve the full equation independently along Fourier characteristics using the implicit midpoint rule with 512 time steps. The reference contours were stable under refinement. We used no full-solution data for training or model selection.

\begin{figure}[H]
\centering
\includegraphics[width=\linewidth]{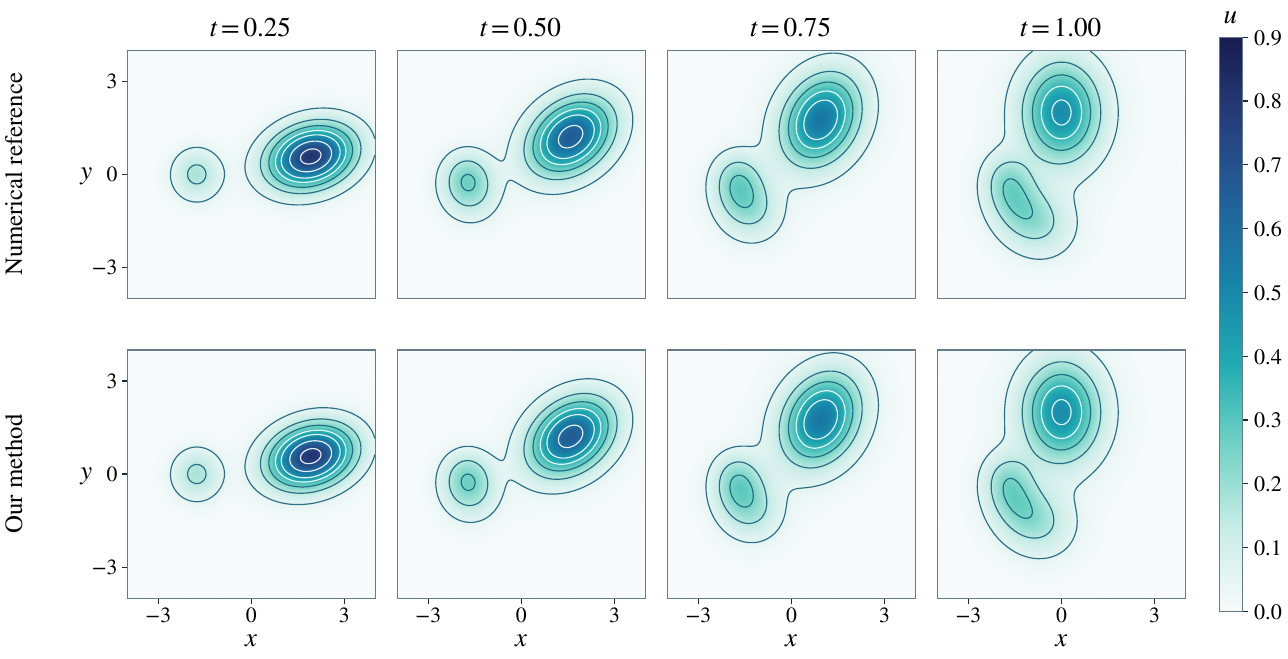}
\caption{Full solution in the rotating flow on the observation window $[-4,4]^2$. The numerical reference (top) and our prediction (bottom) share the same color scale and contour levels.}
\label{fig:rotating}
\end{figure}

In Figure~\ref{fig:rotating}, the initial pulse broadens and decreases in height as it moves counterclockwise toward $(0,2)$. The flow carries material from the fixed source into the lower half-plane, forming a curved plume. Our method reproduces both the rotation of the pulse and the elongation of the plume. At all four times, the two dominant peaks in the prediction and the numerical reference lie at the same points on the $192\times192$ observation grid.
\par
\endgroup
\FloatBarrier
\Needspace{10\baselineskip}

\section{Conclusions}
We have presented a Fourier-based PINN--FNO composite solver for linear fractional advection--diffusion equations, motivated by high-dimensional applications. The Fourier multiplier converts the fractional Laplacian into a pointwise frequency-space operation, avoiding direct evaluation of the nonlocal integral. Linearity separates the solution into homogeneous evolution and a source-response component. A frequency-domain PINN learns the homogeneous component, while an FNO approximates the source-to-response map derived from Duhamel's principle. Their superposition reconstructs the full solution, and characteristic amplitudes guide scaling and loss normalization.

The studies cover three one-dimensional problems and a two-dimensional Gaussian problem over ten fractional orders. In one dimension, the solver is most competitive at intermediate to high orders, with performance depending on the metric and solution regularity. On the two-dimensional Gaussian benchmark, it achieves the lowest MAE and RMSE among four neural solvers at all ten orders. In the rotating flow, the predicted contours agree closely with the numerical reference for both the moving pulse and the source-driven plume. These results indicate promise for higher-dimensional extensions, but the present experiments do not establish genuinely high-dimensional performance. The four quantitative benchmarks use prescribed sources and initial data, one initialization per configuration, and physical-unit errors.

The rotating example exploits the rotational invariance of the fractional Laplacian. More general velocity fields can couple Fourier modes and require a different treatment. Future studies will address three-dimensional and higher-dimensional benchmarks, complex geometries and boundary conditions, more general variable coefficients and nonlinear equations, training efficiency, error estimation, and theoretical analysis. The framework thus offers a promising direction toward high-dimensional fractional PDEs, subject to further validation of accuracy and computational cost.

\end{document}